\documentclass[11pt,reqno]{amsart}
\usepackage{amssymb,amsmath, bbm}
\usepackage{tikz, hyperref}

\newtheorem{theorem}{Theorem}[section]
\newtheorem{proposition}[theorem]{Proposition}
\newtheorem{definition}[theorem]{Definition}
\newtheorem{remark}[theorem]{Remark}
\newtheorem{lemma}[theorem]{Lemma}

\newtheorem{innercustomthm}{Theorem}
\newenvironment{customthm}[1]
  {\renewcommand\theinnercustomthm{#1}\innercustomthm}
  {\endinnercustomthm}

\newtheorem{innercustomrk}{Remark}
\newenvironment{customrk}[1]
  {\renewcommand\theinnercustomrk{#1}\innercustomrk}
  {\endinnercustomrk}

\newtheorem{innercustomprop}{Proposition}
\newenvironment{customprop}[1]
  {\renewcommand\theinnercustomprop{#1}\innercustomprop}
  {\endinnercustomprop}

\numberwithin{equation}{section}

\newcommand{\Zzz}{{\mathbb Z}}

\DeclareMathOperator{\PS}{PS}
\DeclareMathOperator{\Vol}{Vol}

\makeatletter
\@namedef{subjclassname@2020}{%
  \textup{2020} Mathematics Subject Classification}
\makeatother

\newcommand{\vanish}[1]{}

\begin{document}

\vspace*{-20 mm}

\title{Continuous parking sequences}
\author{Richard Ehrenborg, Stephan Wagner, and Mei Yin}

\address{Department of Mathematics, University of Kentucky,
Lexington, KY 40506-0027, USA.
\hfill\break \tt
\url{https://www.math.uky.edu/~jrge/},
  richard.ehrenborg@uky.edu.}

\address{Institut f\"ur Diskrete Mathematik, TU Graz
8010 Graz, Austria,
\hfill\break
and Department of Mathematics, Uppsala University,
751 06 Uppsala, Sweden.
\hfill\break \tt 
\url{https://www.math.tugraz.at/~wagner/},
stephan.wagner@tugraz.at.}

\address{Department of Mathematics, University of Denver,
Denver, CO 80208, USA.
\hfill\break \tt
\url{https://cs.du.edu/~meiyin/},
mei.yin@du.edu.}

\subjclass[2020]
{Primary
05A15, 
Secondary
52A38, 
60C05. 
}

\keywords{parking sequences; trailer; volume of parking set; distribution of parking preference.
}

\begin{abstract}
We introduce the notion of continuous parking sequences
as a continuous analogue of parking functions.
We allow the cars to have different lengths
and the street to be longer than the sum of the lengths of the cars.
We determine the volume of the set of
continuous parking sequences.
Furthermore, we study the distribution
where the first car, respectively, the last car
would like to park.
Finally, we consider a discrete analogue.
\end{abstract}

\maketitle

\section{Introduction: Continuous parking sequences}
\label{sec:intro}
Parking functions were introduced by Konheim and Weiss~\cite{bib:KW} in the study of
the linear probes of random hashing functions.
The original concept may be formulated in terms of a linear parking lot with $n$ available spots and $n$ cars each
with a stated parking preference. Each car will, in order, attempt to park in its preferred spot. If the car finds its preferred spot occupied, it will move to the next
available slot. A {\em parking function} is a sequence of parking preferences that will
allow all $n$ cars to park according to this rule.

Nowadays, parking functions are an established area of research and appear all over combinatorics, probability, group theory, computer science, and beyond. The parking problem has counterparts in the enumerative theory of trees and forests~\cite{CM}, in the analysis of noncrossing partitions and hyperplane arrangements~\cite{Stanley1,Stanley2}, in the configuration of abelian sandpiles~\cite{CR}, in the combinatorics of the space of diagonal harmonics~\cite{Haiman}, among others. We refer to Yan~\cite{yan2015parking} for a comprehensive survey.

There are many generalizations of parking functions, and they often arise via changes to the cars, to their preferences, or to the parking protocol imposed. 
Such generalizations include cars having varying lengths (parking sequences and assortments~\cite{AY2021, ChenAssortments, Ehrenborg_Happ, Ehrenborg_Happ_trailer}), cars having an interval or subset of preferences (interval and subset parking functions~\cite{BrandtUnitInterval, colaric2020interval, SpiroSubset}), cars being able to first seek for parking backwards when finding their preference occupied ($k$-vacillating and $k$-Naples parking functions~\cite{kNaplesthroughCatalan,bib:NaplesPF,countingKnaples}),
cars being bumped out of their preference by a later car in the queue (MVP parking functions and Robin Hood hashing~\cite{MVP, Janson}), or cars whose parking outcome involves randomness (probabilistic parking functions~\cite{harris2025, stanley2023, tian2022}).

Researchers have also looked into extending the discrete parking models into the continuous setting. Building upon an earlier work by Chassaing and Louchard \cite{CL2002}, Bertoin and Miermont \cite{Bertoin2005} examined the parking problem for caravans. A caravan is formed when several cars arrive simultaneously at the same preferred spot. The caravan is then broken into several pieces to fill as much as possible the holes left open by the previous caravans that are at or after its preference. Marckert and Varin \cite{marckert2025} investigated the lazy bulldozer parking model. The $n$ bulldozers are each $1/n$ in length and arrive in order with a preferred spot. If the chosen place for the bulldozer is already occupied, the bulldozer searches for the first free point to the right of its preferred spot and parks on a block of length $1/n$, pushing what is needed to clear the place it wants. The study of connected components in these parking processes is related to right diffusion at constant speed.
Note that there are subtle differences between the open/closed representation of the occupied spaces and the processing of zero masses in \cite{Bertoin2005} and \cite{marckert2025}.

These continuous parking models bear some similarity with R\'{e}nyi's parking problem (or 1D sequential interval packing problem) \cite{Renyi}, where random disjoint intervals of length $\epsilon << 1$ are packed in a unit interval in sequence until the remaining space prevents placing any new segment. There have been many applications of the parking (packing) problem in the physical sciences, including molecular adsorption on surfaces, modelling of reservation systems, and construction of error-correcting codes, to mention a few. Extensions of R\'{e}nyi's model have thus been considered along different directions. Coffman et al.\ \cite{Coffman} incorporated both a time and a space variable into the transient analysis for the on-line interval packing by random intervals.
Baryshnikov and Gnedin \cite{Baryshnikov} examined the sequential packing process where the random intervals could take arbitrarily small lengths so that any fixed gap of the unit interval may be packed with positive probability. Bertoin \cite{Bertoin2004} investigated the problem of random covering of a unit circle, where drops of paint fall uniformly on the circle and are brushed clockwise, with overlaps allowed so some points may be covered this way several times. Clay and Sim\'{a}nyi \cite{Clay2016} studied the discretized version by considering the packing of the one-dimensional discrete lattice interval $\{1, 2, \dots, n+2k-1\}$ with disjoint blocks of $k+1$ integers.

Despite the abundance of research into parking functions and their generalizations, one critical aspect about the real life parking scenario has nevertheless not been explored. That is, the length of each car as well as its preferred spot are not necessarily integers; they could very well just be real numbers. Our current work aims to fill this gap by considering {\em continuous parking sequences}. We illustrate the concept via parking cars, but just as discrete parking functions, continuous parking sequences may be equivalently formulated as a hashing procedure, where items of varying sizes are inserted into the hash table.

Let $\vec{a} = (a_{0}, a_{1}, \ldots, a_{n})$ be $n+1$
positive real numbers.
Assume there is a street of length $t$,
that is, the half-open interval $[0,t)$.
A trailer of length $a_{0}$ occupies the beginning of the street,
that is, the interval $[0,a_{0})$.
Let there be $n$ cars $C_{1},\ldots,C_{n}$
of lengths $a_{1}$ through $a_{n}$. Each car $C_{i}$ has a preferred spot~$x_{i} \in [0,t)$.
\begin{definition}
The sequence $\vec{x} = (x_{1},x_{2}, \ldots,x_{n})$ is
a continuous $\vec{a}$-parking sequence
if the  cars
in the order~$C_{1}$ through $C_{n}$
can park according to the following rule.
Initially let the set $S_{0}$ be the interval~$[0,a_{0})$,
the spot occupied by the trailer.
\begin{quote}
{\normalsize 
Starting at position $x_{i}$,
car $C_{i}$
looks for the first empty spot.
That is, the position $y_{i} = \min\{x \geq x_{i} : x \not\in S_{i-1}\}$.
If $y_{i}+a_{i} \geq t$ then the car is off the street
and the result is not an $\vec{a}$-parking sequence.
If the intersection
$[y_{i},y_{i}+a_{i}) \cap S_{i-1}$ is non-empty
then there will be a collision, and the result is not an $\vec{a}$-parking sequence.
Otherwise let the $i$th car~$C_{i}$ park at $[y_{i},y_{i}+a_{i})$
and set $S_{i} = S_{i-1} \cup [y_{i},y_{i}+a_{i})$.
}
\end{quote}
\label{definition_parking_sequence}
\end{definition}

Here a car seeks to park only once by attempting to park when it locates the first available spot $y_i$ at or
after its preference $x_i$, and ``gives up'' if it does not fit into $[y_i, y_i+a_i)$. Observe that the use of minimum in the definition is valid
since all the cars are viewed as half-open intervals.

This continuous parking definition might feel a bit arbitrary, but it is actually a very natural generalization of its discrete counterpart. While the discrete setting models a linear parking lot where all parking spots have the same designated size, the continuous setting models parallel parking on a street where the car size matters. The introduction of the trailer might feel artificial, but it provides a crucial step in our analysis. Specifically, cars that park earlier may be seen as trailers for cars that arrive later; see the proof of Proposition \ref{prop:recursion} for an application of this idea. We could very well take the trailer size $a_0=0$ for an empty street. The parking algorithm in both the discrete and continuous settings are the same: each entering car attempts to park only once at the first available spot at or after its preference.

\begin{figure}
\begin{center}
\begin{tikzpicture}[scale = 0.5]
\filldraw[gray!20] (9,0) rectangle (10,10);
\filldraw[gray!10] (3,0) -- (5,0) -- (5,3) -- (9,7) -- (9,10) -- (0,10) -- (0,8)
-- (7,8) -- (7,7) -- (3,3) -- cycle;
\draw[->,thick] (-0.5,0) node[below]{\small $0$} -- (2, 0) node[below]{\small $2$} -- (4, 0) node[below]{\small $4$} -- (6, 0) node[below]{\small $6$} -- (8, 0) node[below]{\small $8$} -- (10, 0) node[below]{\small $10$} -- (11.5,0) node[below]{$x_{1}$};
\draw[->,thick] (0,-0.5) -- (0, 2) node[left]{\small $2$} -- (0, 4) node[left]{\small $4$} -- (0, 6) node[left]{\small $6$} -- (0, 8) node[left]{\small $8$} -- (0, 10) node[left]{\small $10$} -- (0,11.5) node[left]{$x_{2}$};
\draw[thick] (0,0) rectangle (10,10);
\draw (9,0) rectangle (10,10);
\draw (3,0) -- (5,0) -- (5,3) -- (9,7) -- (9,10) -- (0,10) -- (0,8)
-- (7,8) -- (7,7) -- (3,3) -- cycle;
\foreach \xx in {1,2, ..., 10} {\draw (\xx,0.08) -- (\xx,-0.08);};
\foreach \yy in {1,2, ..., 10} {\draw (0.08,\yy) -- (-0.08,\yy);};
\end{tikzpicture}
\hspace*{10 mm}
\begin{tikzpicture}[scale = 0.5]
\filldraw[gray!20] (8,0) rectangle (10,10);
\filldraw[gray!10] (3,0) -- (4,0) -- (4,3) -- (8,7) -- (8,10) -- (0,10) -- (0,9)
-- (7,9) -- (7,7) -- (3,3) -- cycle;
\draw[->,thick] (-0.5,0) node[below]{\small $0$} -- (2, 0) node[below]{\small $2$} -- (4, 0) node[below]{\small $4$} -- (6, 0) node[below]{\small $6$} -- (8, 0) node[below]{\small $8$} -- (10, 0) node[below]{\small $10$} -- (11.5,0) node[below]{$x_{1}$};
\draw[->,thick] (0,-0.5) -- (0, 2) node[left]{\small $2$} -- (0, 4) node[left]{\small $4$} -- (0, 6) node[left]{\small $6$} -- (0, 8) node[left]{\small $8$} -- (0, 10) node[left]{\small $10$} -- (0,11.5) node[left]{$x_{2}$};
\draw[thick] (0,0) rectangle (10,10);
\draw (8,0) rectangle (10,10);
\draw (3,0) -- (4,0) -- (4,3) -- (8,7) -- (8,10) -- (0,10) -- (0,9)
-- (7,9) -- (7,7) -- (3,3) -- cycle;
\foreach \xx in {1,2, ..., 10} {\draw (\xx,0.08) -- (\xx,-0.08);};
\foreach \yy in {1,2, ..., 10} {\draw (0.08,\yy) -- (-0.08,\yy);};
\end{tikzpicture}
\end{center}
\caption{The two parking sets
$\PS(10; (3,1,2))$ and
$\PS(10; (3,2,1))$.
The dark gray region is where the first car fails to park.
The light gray region is where the second car fails to park. The white region is where both cars can park.}
\label{fig:parking_set}
\end{figure}
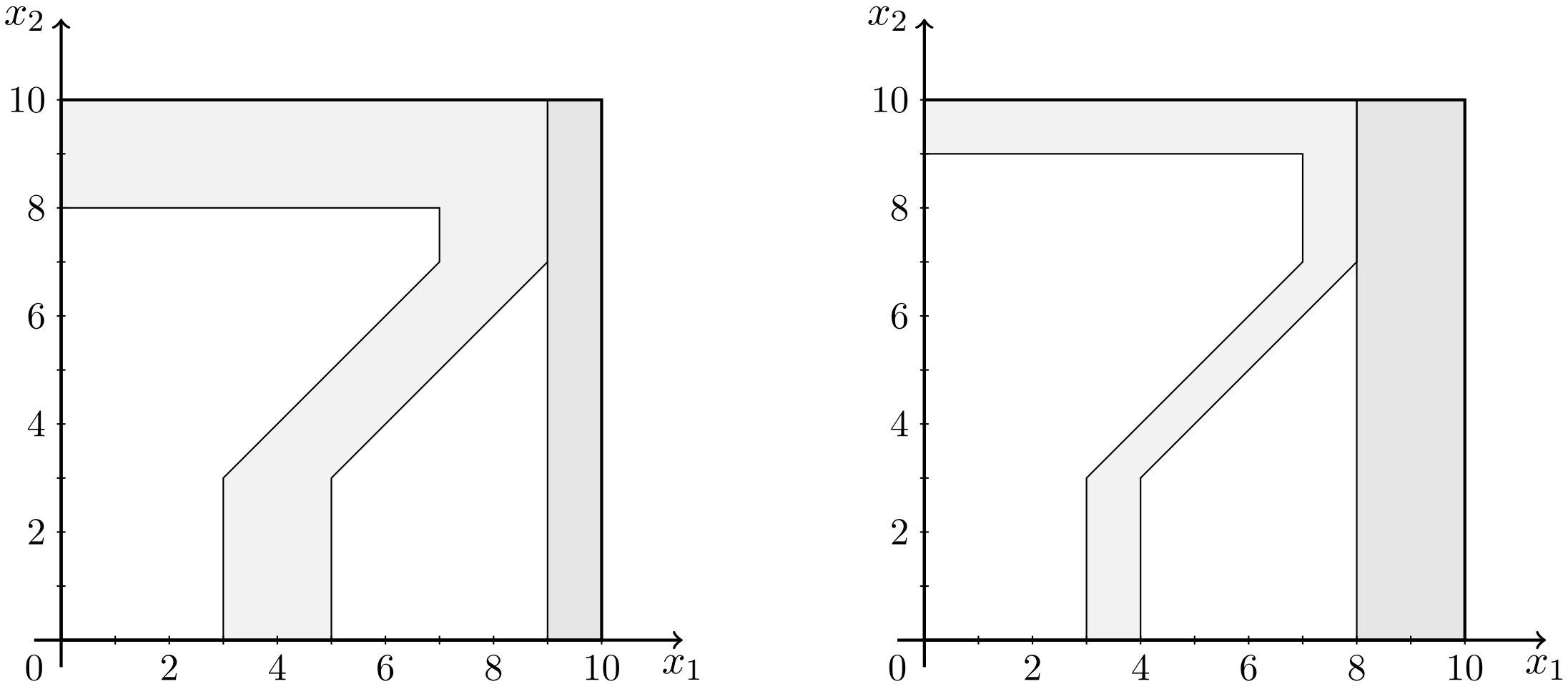

We let $\PS(t; \vec{a}) \subseteq [0,t)^{n}$
be the set of all $\vec{a}$-parking sequences
$\vec{x} = (x_{1}, \ldots, x_{n})$
where the list $\vec{a} = (a_{0}, a_{1}, \ldots, a_{n})$
records the lengths of the trailer and the cars. The set $\PS(t; \vec{a})$
is referred to as the {\em continuous parking set}, or simply 
{\em parking set}. See Figure~\ref{fig:parking_set}
for an illustration of this concept.
Furthermore, let $f(t; \vec{a})$ be the volume 
of the parking set $\PS(t; \vec{a})$,
that is,
\begin{align*}
f(t; \vec{a})
& =
\Vol(\PS(t; \vec{a})) .
\end{align*}

Given an $\vec{a}$-parking sequence $\vec{x} \in \PS(t; \vec{a})$, we say it is permutation invariant
if for all permutations $\sigma$ on $[n]:=\{1, 2, \dots, n\}$, the rearrangement $\sigma(\vec{x})$ of parking preferences $\vec{x}$, along with the rearrangement $\sigma(\vec{a})$ of car lengths $\vec{a}$, satisfies $\sigma(\vec{x}) \in \PS(t; \sigma(\vec{a}))$. While all parking functions are
permutation invariant, this is not the case for parking sequences in general. For example, $(4, 3) \notin \PS(10; (3, 1, 2))$ while $(3, 4) \in \PS(10; (3, 2, 1))$. We also note that unlike parking functions, decreasing parking preferences of a valid parking sequence may not necessarily produce a valid parking sequence. For example, $(4, 5) \in \PS(10; (3, 1, 2))$ while $(4, 3) \notin \PS(10; (3, 1, 2))$. Indeed, even the volume of the parking set $f(t; \vec{a})$ depends on the order that the cars enter. For example, $f(10; (3, 1, 2))=56$ while $f(10; (3, 2, 1))=63$. See Figure~\ref{fig:parking_set}.

One of our main goals for this paper is to derive an explicit formula for the volume $f(t; \vec{a})$. Observe that if $a_{0}+a_{1}+\cdots+a_{n} > t$, then there is not
enough room to park all cars and hence the volume
$f(t; \vec{a})$ is zero. It is thus natural to introduce the Heaviside function $u_{p}(t)$, which is defined by
\begin{align*}
u_{p}(t)
& =
\begin{cases}
1& \text{ if } t \geq p , \\
0 & \text{ if } t < p .
\end{cases}
\end{align*}
We further introduce a degree $n$ polynomial $g(t; \vec{a})$,
\begin{align*}
g(t; \vec{a})
& =
(t + a_{0})
\cdot
(t + a_{0} + a_{1})
\cdots
(t + a_{0} + a_{1} + \cdots + a_{n-1}) .
\end{align*}
In Section~\ref{sec:main} we will establish a convolution identity for the polynomial $g(t; \vec{a})$, which will provide the key arguments for our main volume theorem.

\begin{customthm}{\ref{thm:main1}}
The volume of the parking set $\PS(t; \vec{a})$ is given by
\begin{align*}
f(t; \vec{a})
& =
u_{a_{0}+a_{1}+\cdots+a_{n}}(t)
\cdot
g(t - a_{0} - a_{1} - \cdots - a_{n}; \vec{a}) \\
& =
u_{a_{0}+a_{1}+\cdots+a_{n}}(t) \cdot
(t - a_{1} - \cdots -a_{n})
\cdot
(t - a_{2} - \cdots -a_{n})
\cdots
(t - a_{n}) .
\end{align*}
\end{customthm}

We also aim to understand how these continuous parking sequences differ from discrete parking functions in terms of the probability of parking. For parking functions, each car has length one and the preference spot is always an integer in $\{0, 1, \dots, t-1\}$, where $t$ is the length of the street. Suppose there is a trailer of length one parked at the beginning of the street. Then in essence, we are parking $t-1$ cars on $t$ spots, and the probability of successful parking is $2(t+1)^{t-2} / t^{t-1}$. Now let us consider parking $t-1$ cars on a street of length $t$ in the context of parking sequences. Still assume that each car has length one and there is a trailer of length one parked at the beginning of the street. Using that $a_0=a_1=\cdots=a_{t-1}=1$ in Theorem~\ref{thm:main1}, the probability of successful parking is $f(t; \vec{a}) / t^{t-1} = (t-1)! / t^{t-1}$. Intuitively, making the parking preferences continuous increases the possibility of collisions and hence decreases the probability of parking.

Proceeding further, in Sections~\ref{sec:dist_first}
and~\ref{sec:dist_last}
we derive some nice distribution properties of the first car and the last car for a uniformly sampled continuous parking sequence from the parking set.
\begin{customthm}{\ref{thm:firstcar_wants}}
Fix the vector of car lengths $(a_0,a_1,\dots,a_n)$ and the street length $t \geq \sum_{i=0}^n a_i$, and take $(x_1, \dots, x_n)$ uniformly from the set of all continuous $\vec{a}$-parking sequences.
The expected value of where the first car~$C_1$ would like to park is
\begin{align*}
\frac{a_0^2 \cdot (t-a_2-\cdots-a_n)+2a_0t \cdot (t-a_0-\cdots-a_n)+t \cdot (t-a_0-\cdots-a_n)^2}{2(t-a_1-\cdots-a_n) \cdot (t-a_2-\cdots-a_n)}.
\end{align*}
The expected value of where the car $C_1$ actually parks is
\begin{align*}
\frac{2a_0^2 \cdot (t-a_2-\cdots-a_n)+2a_0t \cdot (t-a_0-\cdots-a_n)+t \cdot (t-a_0-\cdots-a_n)^2}{2(t-a_1-\cdots-a_n) \cdot (t-a_2-\cdots-a_n)}.
\end{align*}
\end{customthm}

Despite being the first in the queue, it is quite interesting that the probability of the first car to park in its desired spot could already be anticipated before all cars park.

\begin{customrk}{\ref{rk:first}}
Implicitly, the proof of the previous theorem also shows that the probability that the first car does not park in its desired spot is $a_0/(t-a_1-\cdots - a_n)$. See Section~\ref{sec:dist_first}.
\end{customrk}

It is even more interesting to consider the last car, whose desired spot is equal in distribution to a uniformly distributed random variable on the interval $[0, t-a_n]$. The $(n-1)$-dimensional volume of the parking set $\PS(t; \vec{a})$ conditioned on the choice $x_n=x$, where $x\in [0, t-a_n]$, turns out to be constant.

\begin{customthm}{\ref{thm:dist_last_car}}
Fix the vector of car lengths $(a_0,a_1,\dots,a_n)$ and the street length $t \geq \sum_{i=0}^n a_i$, and take $(x_1, \dots, x_n)$ uniformly from the set of all continuous $\vec{a}$-parking sequences. Then the last car $C_n$'s desired spot $x_n$ is equal in distribution to a uniformly distributed random variable on the interval $[0,t-a_n]$.
\end{customthm}

\begin{customthm}{\ref{thm:density_last_car}}
Fix the vector of car lengths $(a_0,a_1,\dots,a_n)$ and the street length $t \geq \sum_{i=0}^n a_i$, and take $(x_1, \dots, x_n)$ uniformly from the set of all continuous $\vec{a}$-parking sequences. Then the $(n-1)$-dimensional volume of the parking set conditioned on the choice $x_n$ of car $C_n$ identically equals $f(t; \vec{a}) / (t-a_n)$ on the interval $[0,t-a_n]$.
\end{customthm}

\begin{figure}
\begin{center}
\begin{tikzpicture}[scale = 0.5]
\fill[gray!15] (0,0) rectangle (12,12);
\filldraw[white] (0,0) -- (3,0) -- (3,3) -- (5,5) -- (5,6) -- (4,5) -- (0,5) -- cycle;
\filldraw[white] (9,0) -- (11,0) -- (11,5) -- (9,3) -- cycle;
\filldraw[white] (0,9) -- (4,9) -- (5,10) -- (0,10) -- cycle;
\draw[->,thick] (-0.5,0) node[below]{\small $0$} -- (2, 0) node[below]{\small $2$} -- (4, 0) node[below]{\small $4$} -- (6, 0) node[below]{\small $6$} -- (8, 0) node[below]{\small $8$} -- (10, 0) node[below]{\small $10$} -- (12, 0) node[below]{\small $12$} -- (13.5,0) node[below]{$x_{1}$};
\draw[->,thick] (0,-0.5) -- (0, 2) node[left]{\small $2$} -- (0, 4) node[left]{\small $4$} -- (0, 6) node[left]{\small $6$} -- (0, 8) node[left]{\small $8$} -- (0, 10) node[left]{\small $10$} -- (0, 12) node[left]{\small $12$} -- (0,13.5) node[left]{$x_{2}$};
\draw[thick] (0,0) rectangle (12,12);
\draw (0,0) -- (3,0) -- (3,3) -- (5,5) -- (5,6) -- (4,5) -- (0,5) -- cycle;
\draw (9,0) -- (11,0) -- (11,5) -- (9,3) -- cycle;
\draw (0,9) -- (4,9) -- (5,10) -- (0,10) -- cycle;
\foreach \xx in {1,2, ..., 12} {\draw (\xx,0.08) -- (\xx,-0.08);};
\foreach \yy in {1,2, ..., 12} {\draw (0.08,\yy) -- (-0.08,\yy);};
\end{tikzpicture}
\end{center}
\caption{The parking set with $(a_{0},a_{1},a_{2},a_{3}) = (3,1,2,4)$ and $t=12$ when it is known a priori that the preferred spot of car $C_3$ is $x_3=5$. The white region is where all cars can park.}
\label{fig:restricted_parking_set}
\end{figure}
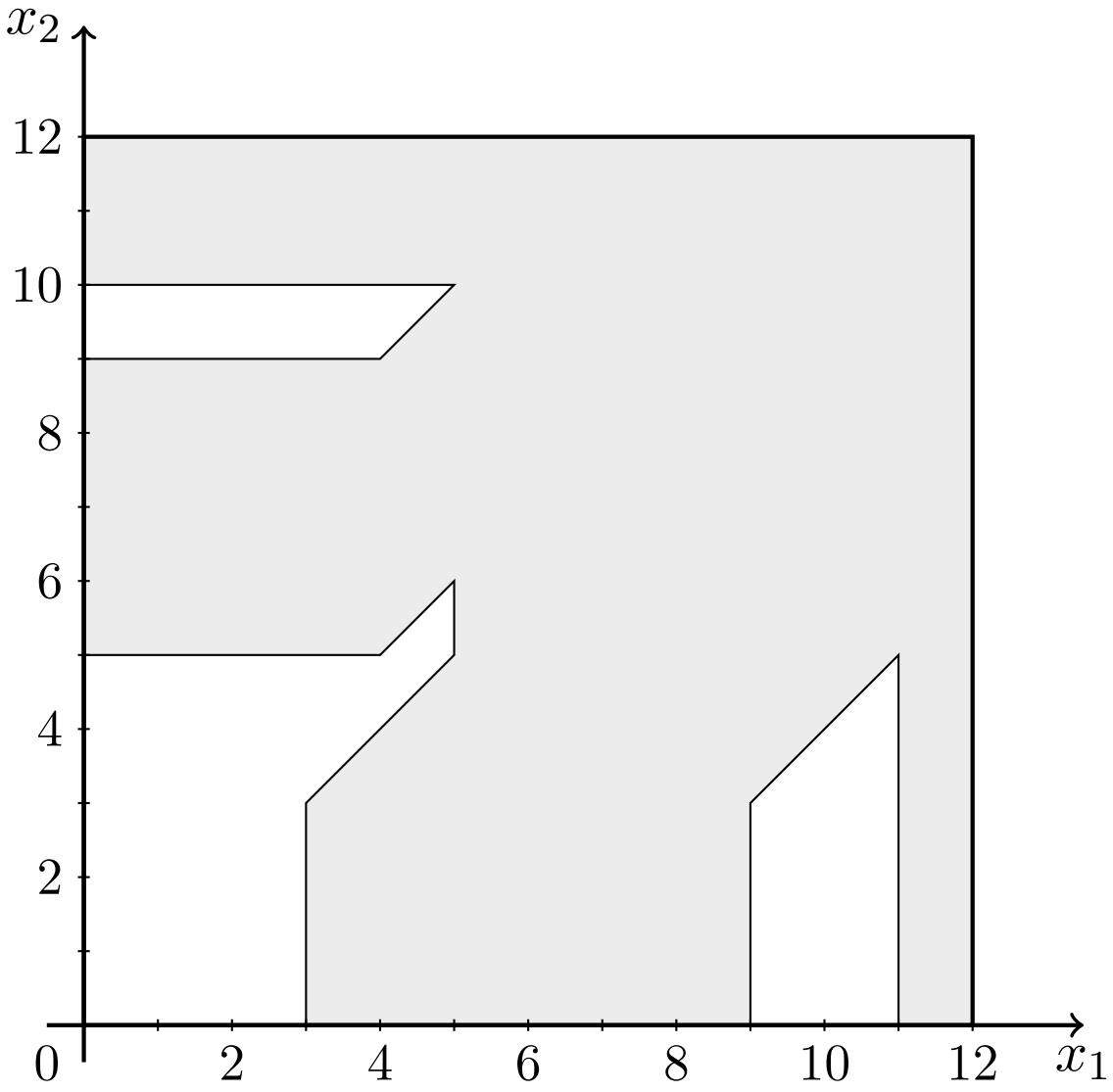

As an example, consider the parking set $\PS(12; (3,1,2,4))$. The $2$-dimensional volume of the restricted parking set when $x_3=5$ (see Figure~\ref{fig:restricted_parking_set}) is exactly $$f(12; (3, 1, 2, 4))/(12-4)=(12-1-2-4)\cdot (12-2-4)=30.$$ We also remark that the $i$th car for $1\leq i\leq n-1$ generally does not display equally nice distribution properties. See Remark~\ref{rk:generic_car}.

Lastly, in Section~\ref{sec:integer} we restrict our attention to $\vec{a}$-parking sequences where all car lengths $a_i$ as well as the length of the street $t$ are integers and compare the generic continuous setting with the restricted integer setting. If all coordinates $x_i$ of the $\vec{a}$-parking sequence are integers, then all cars eventually park in integer positions.

\begin{customthm}{\ref{thm:integer_pf}}
Let $a_1,a_2,\ldots,a_n$ and $t$ be positive integers,
and let $a_0$ be a nonnegative integer.
Set $\vec{a}=(a_0, a_1, \dots, a_n)$.
The number of integer $\vec{a}$-parking sequences for cars of lengths $a_1,a_2,\ldots,a_n$ with a trailer of length $a_0$ on a street of length $t$ is
\begin{equation*}
N(t; \vec{a})
=u_{a_{0}+a_{1}+\cdots+a_{n}}(t) \cdot
\Big(t + 1 - \sum_{i=1}^n a_i \Big) \cdot
\prod_{j=2}^n \Big(t + 1 - \sum_{i=j}^n (a_i-1) \Big).
\end{equation*}
\end{customthm}

From Theorem \ref{thm:integer_pf}, we readily derive the Ehrhart polynomial of the parking set
$\PS(t;\vec{a})$. 

\begin{customprop}{\ref{prop:Ehrhart}}
Let $a_1,a_2,\ldots,a_n$ and $t$ be positive integers,
and let $a_0$ be a nonnegative integer.
Set $\vec{a}=(a_0, a_1, \dots, a_n)$.
The Ehrhart polynomial of the parking set
$\PS(t;\vec{a})$ is given by
\begin{align*}
|\lambda \cdot \PS(t;\vec{a}) \cap \Zzz^{n}|
& =
u_{a_{0}+a_{1}+\cdots+a_{n}}(t) \cdot
\Big(\lambda t + 1 - \sum_{i=1}^{n} \lambda a_i \Big) \cdot
\prod_{j=2}^{n}
\Big(\lambda t + 1 - \sum_{i=j}^{n} (\lambda a_i-1) \Big) .
\end{align*}
\end{customprop}

By considering the coefficient of $\lambda^n$ in the Ehrhart polynomial, we recover the volume of the parking set (Theorem \ref{thm:main1}) in the case when $t$ and $a_0$ through $a_n$ are integers. By considering the constant coefficient in the Ehrhart polynomial, we derive that the parking set has $n!$ connected components, where each component is a finite union of closed polytopes. This shows the interconnections of the different perspectives on this parking scenario. We note the similarities and differences between the results for our parking polytope and the corresponding results for the Pitman-Stanley parking polytope \cite[Theorems 11 and 13]{PS2}.

A central idea in our derivation is the parking sequence shuffle construction, which breaks up a parking sequence into disjoint non-interacting segments separated by empty spots. Though the segments themselves are disjoint and non-interacting, exactly which car belongs to which segment could be changed, and swapping cars between segments is called a shuffle. This is in analogy with the corresponding parking function shuffle construction in the papers of Diaconis and Hicks~\cite{DH} and Kenyon and Yin~\cite{KY} and references therein. 

We give a glimpse into this construction in the special case when the length $t$ of the street equals  $\sum_{i=0}^n a_i$. The trailer and cars $C_1, \dots, C_{n-1}$ have all parked along the
street before the last car $C_n$ enters, leaving only an empty spot of length $a_n$ for $C_n$ to park at. We denote the beginning of this spot by $y_n$ and the end of this spot by $y_n+a_n$. The parking protocol implies that cars $C_1, \dots, C_{n-1}$ may be decomposed into two non-interacting parking sequences. The cars belonging to the first parking sequence park before $C_n$ on a street of length $y_n$, and the rest parks after $C_n$ on a street of length $t-(y_n+a_n)$, and each parking sequence fully occupies the part of the street (before and after $C_n$, respectively) with no empty spot left. The first set of cars (a subset of $[1, n-1]$) parks after the trailer of size $a_0$, and the second set of cars (a complementary subset of $[1, n-1]$) could be seen as a limiting case where the trailer is of size $0$, and these two sets of cars are subject to shuffle. This idea will be used throughout our paper, particularly in the proofs of Proposition~\ref{prop:recursion} as well as
Theorems~\ref{thm:firstcar_wants}, \ref{thm:dist_last_car}, \ref{thm:density_last_car}, and~\ref{thm:integer_pf}.

We end this introduction by considering the
structure of the parking set $\PS(t;\vec{a})$.

\begin{figure}
\begin{center}
\begin{tikzpicture}[scale = 0.5]
\filldraw[pink] (3,3) -- (3,8) -- (7,8) -- (7,7) -- cycle;
\filldraw[pink] (5,0) -- (5,3) -- (9,7) -- (9,0) -- cycle;
\draw[-] (3,3) -- (3,8) -- (7,8) -- (7,7) -- cycle;
\draw[-] (5,0) -- (5,3) -- (9,7) -- (9,0) -- cycle;
\draw[->,thick] (-0.5,0) node[below]{\small $0$} -- (2, 0) node[below]{\small $2$} -- (4, 0) node[below]{\small $4$} -- (6, 0) node[below]{\small $6$} -- (8, 0) node[below]{\small $8$} -- (10, 0) node[below]{\small $10$} -- (11.5,0) node[below]{$x_{1}$};
\draw[->,thick] (0,-0.5) -- (0, 2) node[left]{\small $2$} -- (0, 4) node[left]{\small $4$} -- (0, 6) node[left]{\small $6$} -- (0, 8) node[left]{\small $8$} -- (0, 10) node[left]{\small $10$} -- (0,11.5) node[left]{$x_{2}$};
\foreach \xx in {1,2, ..., 10} {\draw (\xx,0.08) -- (\xx,-0.08);};
\foreach \yy in {1,2, ..., 10} {\draw (0.08,\yy) -- (-0.08,\yy);};
\draw (0,0) rectangle (3,8);
\draw[->] (0.5,0.5) -- (2.5,0.5);
\draw[->] (0.5,1.5) -- (2.5,1.5);
\draw[->] (0.5,2.5) -- (2.5,2.5);
\draw[->] (0.5,3.5) -- (2.5,3.5);
\draw[->] (0.5,4.5) -- (2.5,4.5);
\draw[->] (0.5,5.5) -- (2.5,5.5);
\draw[->] (0.5,6.5) -- (2.5,6.5);
\draw[->] (0.5,7.5) -- (2.5,7.5);
\end{tikzpicture}
\hspace*{10 mm}
\begin{tikzpicture}[scale = 0.5]
\filldraw[pink] (3,3) -- (3,4) -- (7,8) -- (7,7) -- cycle;
\filldraw[pink] (5,0) -- (5,3) -- (9,3) -- (9,0) -- cycle;
\draw[-] (3,3) -- (3,4) -- (7,8) -- (7,7) -- cycle;
\draw[-] (5,0) -- (5,3) -- (9,3) -- (9,0) -- cycle;
\draw[->,thick] (-0.5,0) node[below]{\small $0$} -- (2, 0) node[below]{\small $2$} -- (4, 0) node[below]{\small $4$} -- (6, 0) node[below]{\small $6$} -- (8, 0) node[below]{\small $8$} -- (10, 0) node[below]{\small $10$} -- (11.5,0) node[below]{$x_{1}$};
\draw[->,thick] (0,-0.5) -- (0, 2) node[left]{\small $2$} -- (0, 4) node[left]{\small $4$} -- (0, 6) node[left]{\small $6$} -- (0, 8) node[left]{\small $8$} -- (0, 10) node[left]{\small $10$} -- (0,11.5) node[left]{$x_{2}$};
\foreach \xx in {1,2, ..., 10} {\draw (\xx,0.08) -- (\xx,-0.08);};
\foreach \yy in {1,2, ..., 10} {\draw (0.08,\yy) -- (-0.08,\yy);};
\draw (0,0) rectangle (3,8);
\filldraw[red] (3,4) -- (3,8) -- (7,8) -- cycle;
\filldraw[red] (5,3) -- (9,3) -- (9,7) -- cycle;
\draw[-] (3,4) -- (3,8) -- (7,8) -- cycle;
\draw[-] (5,3) -- (9,3) -- (9,7) -- cycle;
\draw[->,thick] (3,0.2) -- (3,2.8);
\draw[->] (5.5,0.2) -- (5.5,2.8);
\draw[->] (6.5,0.2) -- (6.5,2.8);
\draw[->] (7.5,0.2) -- (7.5,2.8);
\draw[->] (8.5,0.2) -- (8.5,2.8);
\draw[->] (3.5,3.5) -- (3.5,4.3); 
\draw[->] (4.5,4.5) -- (4.5,5.3);
\draw[->] (5.5,5.5) -- (5.5,6.3);
\draw[->] (6.5,6.5) -- (6.5,7.3);
\end{tikzpicture}
\end{center}
\caption{The homotopy equivalence of the sets
$\PS^{0}(10; (3, 1, 2))$, $\PS^{1}(10; (3, 1, 2))$
and $\PS^{2}(10; (3, 1, 2))$.}
\label{fig:parking_set_evolution}
\end{figure}
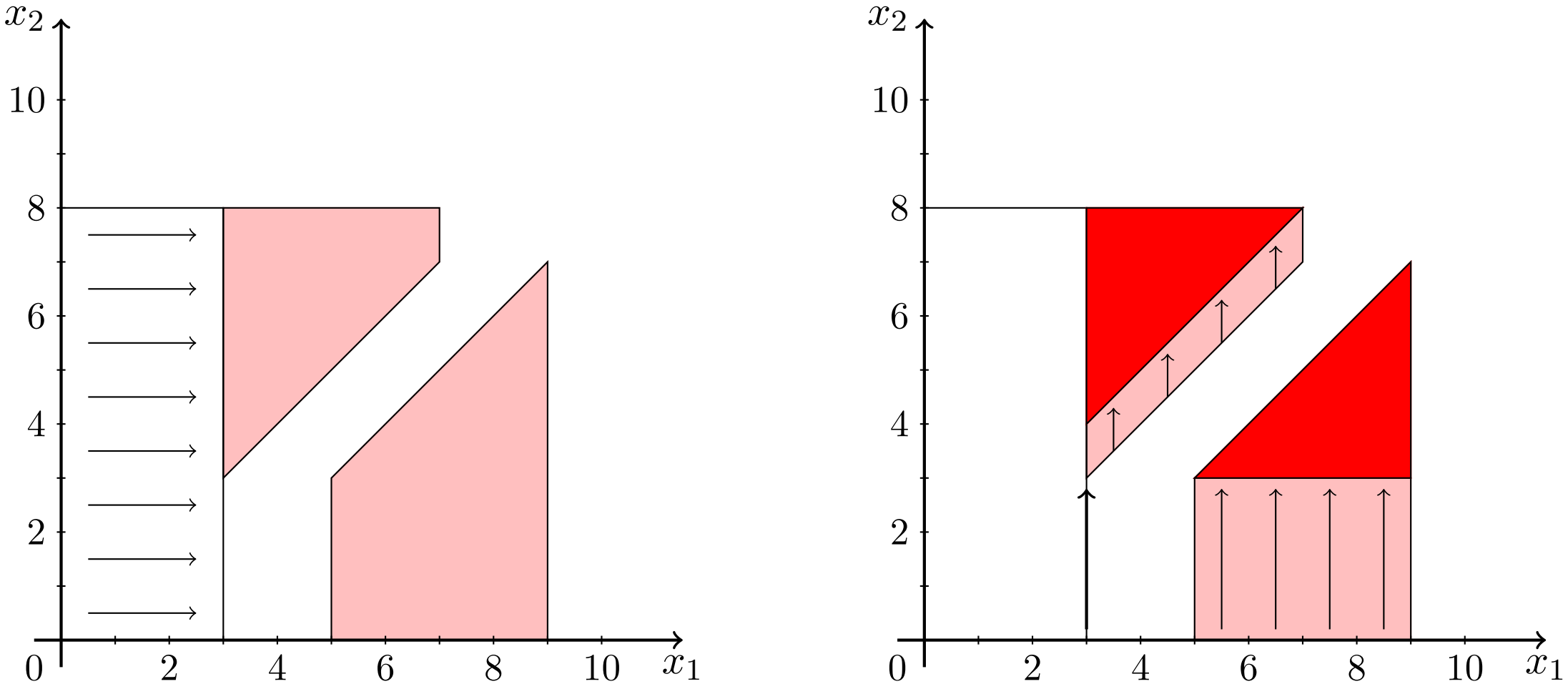

\begin{proposition}
For $a_{0} + a_{1} + \cdots + a_{n} \leq t$,
the parking set $\PS(t;(a_{0},a_{1}, \ldots, a_{n}))$
is homotopy equivalent to $n!$ distinct points.
\end{proposition}
\begin{proof}
Let $\PS^{k}(t;\vec{a})$ be the set of
$\vec{a}$-parking sequences where the $k$ first cars
can park where they desire, that is,
$x_{i} = y_{i}$ for $1 \leq i \leq k$
in the notation of
Definition~\ref{definition_parking_sequence}.
Observe that $\PS^{0}(t;\vec{a})$
is equal to the full parking set $\PS(t;\vec{a})$.
Furthermore, the set $\PS^{n}(t;\vec{a})$
is the disjoint union
\begin{align*}
\PS^{n}(t;\vec{a})
& =
\bigsqcup_{\pi} \Delta_{\pi},
\end{align*}
where $\pi$ ranges over all permutations
in the symmetric group $\mathfrak{S}_{n}$
and $\Delta_{\pi}$ is the closed simplex
\begin{align*}
\Delta_{\pi}
& =
\{\vec{x} :
a_{0} \leq x_{\pi(1)},
x_{\pi(i)} + a_{\pi(i)} \leq x_{\pi(i)+1}
\text{ for } 1 \leq i \leq n-1,
x_{\pi(n)} + a_{\pi(n)} \leq t\}.
\end{align*}
That is, $\Delta_{\pi}$ is the set of $\vec{a}$-parking sequences
where all the cars park where they desire and
in the order
$C_{\pi(1)}$, $C_{\pi(2)}$, $\ldots$, $C_{\pi(n)}$.
Thus, $\PS^{n}(t;\vec{a})$
is the disjoint union of $n!$ closed simplexes
and hence homotopy equivalent to a set of $n!$ points.

We now show that the two sets
$\PS^{k-1}(t;\vec{a})$ and $\PS^{k}(t;\vec{a})$
are homotopy equivalent.
For $\vec{x} \in \PS^{k-1}(t; \vec{a})$,
recall that $x_{k}$ is where the $k$th car $C_{k}$
would like to park and $y_{k}$ is where $C_{k}$ parks.
Let $\vec{z}$ be the vector
$(x_{1}, \ldots, x_{k-1}, y_{k}, x_{k+1}, \ldots, x_{n})$.
Define the collapsing map
$\phi : \PS^{k-1}(t;\vec{a}) \times [0,1]
\longrightarrow \PS^{k}(t;\vec{a})$
by
$\phi(\vec{x},s) = (1-s) \cdot \vec{x} + s \cdot \vec{z}$.
That is, as $s$ increases from $0$ to $1$,
the image of $\phi$ moves in a straight line
from $\vec{x}$ to $\vec{z}$ where only the $k$th
coordinate is changing.
This map collapses the set
$\PS^{k-1}(t;\vec{a})$
onto the set
$\PS^{k}(t;\vec{a})$,
proving the result. See Figure~\ref{fig:parking_set_evolution}.
\end{proof}

\section{The volume of the parking set}
\label{sec:main}

In this section, we compute the volume of the set
of continuous parking sequences.
First, we obtain a convolution identity for
the polynomial $g(t; \vec{a})$.
We start by considering the special case
$t=0$, which we denote by $h(\vec{a})$:
$$h(\vec{a}) = g(0;\vec{a}) = a_{0} \cdot (a_{0}+a_{1}) \cdots (a_{0}+a_{1}+\cdots+a_{n-1}).$$
Note that we can recover the polynomial $g$ by
$g(t;(a_{0},a_{1},\ldots,a_{n})) = h(t+a_{0},a_{1},\ldots,a_{n})$.
For a set $I = \{i_{1} < i_{2} < \cdots < i_{k}\} \subseteq [0,n]$,
we set $\vec{a}_I = (a_{i_{1}},a_{i_{2}},\ldots,a_{i_{k}})$. We let $\overline{I}$ denote the complement of the set $I$.
\begin{lemma}\label{lem:aux-id}
For all $n \geq 1$ and all real numbers $a_{0},a_{1},\ldots,a_{n}$, we have
\begin{align*}
h(a_{0}+a_{1},a_{2},\ldots,a_{n})
& = 
\sum_{\substack{I \subseteq [0,n] \\ 0 \in I, 1 \notin I}}
h(\vec{a}_I) \cdot h(\vec{a}_{\overline{I}}).
\end{align*}
\end{lemma}
\begin{proof}
We use induction on $n$. For $n=1$, the statement is direct,
since it becomes $1 = 1 \cdot 1$. Now assume that the identity holds for some positive integer $n$.
We multiply both sides by the sum
$a_{0}+a_{1}+\cdots+a_{n}$
and obtain
\begin{align*}
h(a_{0}+a_{1},a_{2},\ldots,a_{n},a_{n+1})
& = 
(a_{0}+a_{1}+\cdots+a_{n}) \cdot h(a_{0}+a_{1},a_{2},\ldots,a_{n}) \\
& =
\sum_{\substack{I \subseteq [0,n] \\ 0 \in I, 1 \notin I}}
(a_{0}+a_{1}+\cdots+a_{n}) \cdot h(\vec{a}_I) \cdot h(\vec{a}_{\overline{I}}).
\end{align*}
On the right side of the equation, we split the factor
$a_{0}+a_{1}+\cdots+a_{n}$
into the two sums
$\sum_{i \in I} a_i$ and $\sum_{i \in \overline{I}} a_i$:
\begin{align*}
h(a_{0}+a_{1},a_{2},\ldots,a_{n},a_{n+1})
& =
\sum_{\substack{I \subseteq [0,n] \\ 0 \in I, 1 \notin I}}
\Big(\sum_{i \in I} a_i \Big) \cdot h(\vec{a}_I) \cdot h(\vec{a}_{\overline{I}})
+
\sum_{\substack{I \subseteq [0,n] \\ 0 \in I, 1 \notin I}}
h(\vec{a}_I) \cdot \Big(\sum_{i \in \overline{I}} a_i\Big) \cdot h(\vec{a}_{\overline{I}}) \\
& =
\sum_{\substack{I \subseteq [0,n] \\ 0 \in I, 1 \notin I}}
h(\vec{a}_{I \cup \{n+1\}}) \cdot h(\vec{a}_{\overline{I}})
+
\sum_{\substack{I \subseteq [0,n] \\ 0 \in I, 1 \notin I}}
h(\vec{a}_I) \cdot h(\vec{a}_{\overline{I} \cup \{n+1\}}) \\
& =
\sum_{\substack{J \subseteq [0,n+1] \\ 0 \in J, 1 \notin J}}
h(\vec{a}_J) \cdot h(\vec{a}_{\overline{J}}),
\end{align*}
which completes the induction.
\end{proof}

For two functions $\alpha(t)$ and $\beta(t)$, their convolution
is defined to be the integral
\begin{align*}
\alpha(t) \ast \beta(t)
=
(\alpha \ast \beta)(t)
& =
\int_{0}^{t} \alpha(\tau) \cdot \beta(t-\tau) \: d\tau .
\end{align*}

We now have the following convolution identity for the polynomial $g$.
\begin{theorem}
Let $n \geq 1$ and 
$a_{0},a_{1},\ldots,a_{n}$ be real numbers.
Let $\phi$ be a continuous function
and $\Phi$ be its antiderivative,
that is, $\Phi(t) = \int_0^t \phi(\tau)\,d\tau$.
Then the following identity holds:
\begin{align*}
\sum_{\substack{I \subseteq [0,n] \\ 0 \in I, 1 \notin I}} (\phi(t) g(t;\vec{a}_I)) \ast g(t;\vec{a}_{\overline{I}})
& =
\frac{\Phi(t)}{t} \cdot g(t;(0,a_{0}+a_{1},a_{2},\ldots,a_{n}).
\end{align*}
\label{theorem_convolution_identity_for_g}
\end{theorem}
\begin{proof}
The sum on the left is by definition
\begin{align*}
\sum_{\substack{I \subseteq [0,n] \\ 0 \in I, 1 \notin I}}
(\phi(t) g(t;\vec{a}_I)) \ast g(t;\vec{a}_{\overline{I}})
& =
\sum_{\substack{I \subseteq [0,n] \\ 0 \in I, 1 \notin I}}
\int_{0}^{t}
(\phi(\tau) g(\tau;\vec{a}_I)) \cdot g(t-\tau;\vec{a}_{\overline{I}})\,d\tau \\
& =
\int_{0}^{t} \phi(\tau)
\sum_{\substack{I \subseteq [0,n] \\ 0 \in I, 1 \notin I}}
g(\tau;\vec{a}_I) \cdot g(t-\tau;\vec{a}_{\overline{I}})\,d\tau .
\end{align*}
Let us write $\vec{a}^{t,\tau} = (a_{0}+\tau,a_{1}+t-\tau,a_{2},\ldots,a_{n})$. Then the inner sum becomes
\begin{align*}
\sum_{\substack{I \subseteq [0,n] \\ 0 \in I, 1 \notin I}}
g(\tau;\vec{a}_I) \cdot g(t-\tau;\vec{a}_{\overline{I}})
& = 
\sum_{\substack{I \subseteq [0,n] \\ 0 \in I, 1 \notin I}}
h(\vec{a}^{t,\tau}_I) \cdot h(\vec{a}^{t,\tau}_{\overline{I}}),
\end{align*}
which equals $h(a_{0}+a_{1}+t,a_{2},\ldots,a_{n})$ by Lemma~\ref{lem:aux-id}. This is independent of the variable~$\tau$, so we obtain
\begin{align*}
\sum_{\substack{I \subseteq [0,n] \\ 0 \in I, 1 \notin I}}
(\phi(t) g(t;\vec{a}_I)) \ast g(t;\vec{a}_{\overline{I}}) &= \Big( \int_0^t \phi(\tau)\,d\tau \Big)
\cdot
\sum_{\substack{I \subseteq [0,n] \\ 0 \in I, 1 \notin I}}
g(t;\vec{a}_I) \ast g(t;\vec{a}_{\overline{I}}) \\
& =
\Phi(t)
\cdot h(a_{0}+a_{1}+t,a_{2},\ldots,a_{n}) \\
& =
\frac{\Phi(t)}{t}
\cdot
g(t;(0,a_{0}+a_{1},a_{2},\ldots,a_{n})),
\end{align*}
proving the theorem.
\end{proof}

We now present our main volume theorem.
\begin{theorem}\label{thm:main1}
The volume of the parking set $\PS(t; \vec{a})$ is given by
\begin{align*}
f(t; \vec{a})
& =
u_{a_{0}+a_{1}+\cdots+a_{n}}(t)
\cdot
g(t - a_{0} - a_{1} - \cdots - a_{n}; \vec{a}) \\
& =
u_{a_{0}+a_{1}+\cdots+a_{n}}(t) \cdot
(t - a_{1} - \cdots -a_{n})
\cdot
(t - a_{2} - \cdots -a_{n})
\cdots
(t - a_{n}) .
\end{align*}
\end{theorem}

To prove Theorem~\ref{thm:main1}, we will utilize the convolution identity established in Theorem \ref{theorem_convolution_identity_for_g}
and show that $f(t; \vec{a})$ and $u_{a_{0}+a_{1}+\cdots+a_{n}}(t)
\cdot
g(t - a_{0} - a_{1} - \cdots - a_{n}; \vec{a})$ satisfy the same base case and recursion.

\begin{proposition}\label{prop:recursion}
A recursion for the volume $f(t; \vec{a})$
is given by
\begin{align*}
f(t; \vec{a})
& =
a_{0} \cdot f(t; (a_{0}+a_{1}, a_{2},\ldots,a_{n}))
+
\sum_{\substack{I \subseteq [0,n] \\ 0 \in I, 1 \notin I}}
f(t; \vec{a}_{I})
\ast
f(t; \vec{a}_{\overline{I}}) .
\end{align*}
\label{proposition_recursion}
\end{proposition}
\begin{proof}
Consider how we park the first car $C_{1}$.
Its desired position is $x_{1}=x$.
If $x < a_{0}$ it will park at $y
_1= a_{0}$.
Then we may view the trailer and the first car $C_{1}$
as a new trailer of length $a_{0}+a_{1}$.
The associated volume in this case is
\begin{align}
a_{0} \cdot f(t; (a_{0}+a_{1}, a_{2},\ldots,a_{n})) .
\label{equation_first_term}
\end{align}

The second case is $x \geq a_{0}$ and the first car
parks in its desired spot $y_1=x$.
Let $J$ be a subset of $[2,n]$
corresponding to the indices of cars parking before car $C_{1}$
and let $I = \{0\} \cup J$.
Then to park the cars before $C_{1}$, the associated volume is
$f(x; \vec{a}_{I})$.
Similarly, to park the cars after $C_{1}$, the associated volume is
$f(t-x; \vec{a}_{\overline{I}})$
since we view the first car as the trailer in this case.
Integrating $x$ between $a_{0}$ and~$t$, and summing over all index sets~$J$ (and thus $I$)
yield
\begin{align}
\sum_{J \subseteq [2,n]}
\int_{a_{0}}^{t}
f(x; a_{0}, \vec{a}_{J})
\cdot
f(t-x; a_{1}, \vec{a}_{\overline{J}})
\: dx =\sum_{\substack{I \subseteq [0,n] \\ 0 \in I, 1 \notin I}}
\int_{a_{0}}^{t}
f(x; \vec{a}_{I})
\cdot
f(t-x; \vec{a}_{\overline{I}})
\: dx. 
\label{equation_second_term}
\end{align}
Note that the first factor $f(x; \vec{a}_{I})$ is $0$ when $x$ is less than $a_{0}$.
Hence we may extend the lower bound of the integral to $0$
and write the result as a convolution.
Now summing the two expressions
\eqref{equation_first_term} and \eqref{equation_second_term}
yields the recursion.
\end{proof}

\begin{proposition}
The following relation holds for the polynomial $g$:
\begin{align*}
g(t; \vec{a})
& =
a_{0} \cdot g(t; (a_{0}+a_{1}, a_{2},\ldots,a_{n}))
+
\sum_{\substack{I \subseteq [0,n] \\ 0 \in I, 1 \notin I}}
g(t; \vec{a}_{I})
\ast
g(t; \vec{a}_{\overline{I}}) .
\end{align*}
\label{proposition_g}
\end{proposition}
\begin{proof}
It is enough to observe
\begin{align*}
g(t; \vec{a})
- 
a_{0} \cdot g(t; (a_{0}+a_{1}, a_{2},\ldots,a_{n}))
& =
g(t; (0, a_{0}+a_{1}, a_{2}, \ldots, a_{n})), 
\end{align*}
and hence it follows from
Theorem~\ref{theorem_convolution_identity_for_g}
with the constant function $\phi(t) = 1$.
\end{proof}

We note that the Heaviside function and the convolution
product also satisfy the identity
\begin{align}
(u_{p}(t) \cdot \alpha(t-p)) \ast (u_{q}(t) \cdot \beta(t-q))
& =
u_{p+q}(t) \cdot (\alpha \ast \beta)(t-p-q) .
\label{equation_shift_and_Heaviside}
\end{align}

\begin{proof}[Proof of Theorem~\ref{thm:main1}.]
Take the identity in Proposition~\ref{proposition_g},
replace the variable $t$ by
$t - a_{0} - \cdots - a_{n}$,
and multiply by the Heaviside function
$u_{a_{0} + \cdots + a_{n}}(t)$.
We then obtain
\begin{align*}
u_{a_{0} + \cdots + a_{n}}(t)
& \cdot
g(t - a_{0} - \cdots - a_{n}; \vec{a}) \\
& =
u_{a_{0} + \cdots + a_{n}}(t)
\cdot
a_{0} \cdot g(t - a_{0} - \cdots - a_{n}; (a_{0}+a_{1}, a_{2},\ldots,a_{n})) \\
&\qquad
+
u_{a_{0} + \cdots + a_{n}}(t)
\cdot
\left.
\left(
\sum_{\substack{I \subseteq [0,n] \\ 0 \in I, 1 \notin I}}
g(t; \vec{a}_{I})
\ast
g(t; \vec{a}_{\overline{I}})
\right)
\right|_{t \leftarrow t - a_{0} - \cdots - a_{n}} \\
& =
u_{a_{0} + \cdots + a_{n}}(t)
\cdot
a_{0} \cdot g(t - a_{0} - \cdots - a_{n}; (a_{0}+a_{1}, a_{2},\ldots,a_{n})) \\
&\qquad
+
\sum_{\substack{I \subseteq [0,n] \\ 0 \in I, 1 \notin I}}
\left( u_{\sum_{i \in I} a_{i}}(t)
\cdot
g\left(t - \sum_{i \in I} a_{i}; \vec{a}_{I}\right)\right)
\ast
\left( u_{\sum_{i \in \overline{I}} a_{i}}(t)
\cdot
g\left(t - \sum_{i \in \overline{I}} a_{i}; \vec{a}_{\overline{I}}\right)\right),
\end{align*}
where the last step is
equation~\eqref{equation_shift_and_Heaviside}.
This recursion is the same as in
Proposition~\ref{proposition_recursion}.
By checking the base case when $\vec{a} = (a_{0})$, 
the statement follows.
\end{proof}

\section{Distribution of the first car}
\label{sec:dist_first}

In this section, we derive an explicit distribution
for the first car. As in Section~\ref{sec:main}, we first prove a more complicated convolution identity for the polynomial $g(t; \vec{a})$, which will lead to a major simplification in the proof of our distributional theorems. We start with considering the special case~$h(\vec{a})$. Recall that $h(\vec{a})=g(0; \vec{a})$.

\begin{lemma}\label{lem:aux-id2}
For all $n \geq 2$ and all real numbers $a_{0},a_{1},\ldots,a_{n},b_{0},b_{1},\ldots,b_{n}$, we have
\begin{align*}
\sum_{\substack{I \subseteq [0,n] \\ 0 \in I, 1 \notin I}} \Big( \sum_{i \in I} b_i \Big)
\cdot h(\vec{a}_I)
\cdot h(\vec{a}_{\overline{I}})
& = 
\Big(a_0 b_0 + a_1 b_0 + a_0 \cdot \sum_{j=2}^n b_j \Big)
\cdot
h(a_0+a_1+a_2,a_3,\ldots,a_n).
\end{align*}
\end{lemma}

\begin{remark}
{\rm
If we interpret $h(a_0+a_1+a_2,a_3,\ldots,a_n)$ as
$1/(a_0+a_1)$ for $n = 1$
(which is consistent with $(a_0+a_1) \cdot h(a_0+a_1+a_2,a_3,\ldots,a_n) = h(a_0+a_1,a_2,\ldots,a_n)$
for $n \geq 2$),
then the identity holds even in this case.
}
\label{remark_n=1_first}
\end{remark}

\begin{proof}[Proof of Lemma~\ref{lem:aux-id2}.]
As in the proof of Lemma~\ref{lem:aux-id}, we use induction on $n$. For $n=2$, the statement becomes
\begin{align*}
(b_0+b_2) \cdot h(a_0,a_2) \cdot h(a_1)
+
b_0 \cdot h(a_0) \cdot h(a_1,a_2)
& =
(b_0+b_2) \cdot a_0 + b_0 a_1 \\
& =
(a_0 b_0 + a_1 b_0 + a_0 b_2) \cdot h(a_0+a_1+a_2),
\end{align*}
which is indeed correct. For the induction step, we split into two cases again, depending on whether $n+1$ is in the index set or not:
\begin{align*}
\sum_{\substack{J \subseteq [0,n+1] \\ 0 \in J, 1 \notin J}} &\Big( \sum_{i \in J} b_i \Big) \cdot h(\vec{a}_J) 
\cdot h(\vec{a}_{\overline{J}}) \\
&=
\sum_{\substack{J \subseteq [0,n+1] \\ 0,n+1 \in J; 1 \notin J}} \Big( \sum_{i \in J} b_i \Big) \cdot h(\vec{a}_J) 
\cdot h(\vec{a}_{\overline{J}})
+ \sum_{\substack{J \subseteq [0,n+1] \\ 0 \in J; 1,n+1 \notin J}} \Big( \sum_{i \in J} b_i \Big) \cdot h(\vec{a}_J) 
\cdot h(\vec{a}_{\overline{J}}) \\
&= \sum_{\substack{I \subseteq [0,n] \\ 0 \in I, 1 \notin I}} \Big( \sum_{i \in I \cup \{n+1\}} b_i \Big) \cdot h(\vec{a}_{I \cup \{n+1\}}) \cdot h(\vec{a}_{\overline{I}})
+ \sum_{\substack{I \subseteq [0,n] \\ 0 \in I, 1 \notin I}} \Big( \sum_{i \in I} b_i \Big) \cdot h(\vec{a}_I) 
\cdot h(\vec{a}_{\overline{I} \cup \{n+1\}}) \\
&= \sum_{\substack{I \subseteq [0,n] \\ 0 \in I, 1 \notin I}} \Big( \sum_{i \in I} b_i \Big) \cdot \Big( \sum_{i \in I} a_i \Big) \cdot h(\vec{a}_{I}) \cdot h(\vec{a}_{\overline{I}})
+ \sum_{\substack{I \subseteq [0,n] \\ 0 \in I, 1 \notin I}} b_{n+1}  \cdot \Big( \sum_{i \in I} a_i \Big)
\cdot h(\vec{a}_{I}) \cdot h(\vec{a}_{\overline{I}}) \\
&\qquad
+ \sum_{\substack{I \subseteq [0,n] \\ 0 \in I, 1 \notin I}} \Big( \sum_{i \in I} b_i \Big) \cdot h(\vec{a}_I)
\cdot \Big( \sum_{i \in \overline{I}} a_i \Big) \cdot h(\vec{a}_{\overline{I}}) \\
&= \Big( \sum_{i=0}^n a_i \Big) \cdot
\sum_{\substack{I \subseteq [0,n] \\ 0 \in I, 1 \notin I}} \Big( \sum_{i \in I} b_i \Big)
\cdot h(\vec{a}_{I})
\cdot h(\vec{a}_{\overline{I}})
+ b_{n+1} \cdot
\sum_{\substack{I \subseteq [0,n] \\ 0 \in I, 1 \notin I}} 
\Big( \sum_{i \in I} a_i \Big)
\cdot h(\vec{a}_{I})
\cdot h(\vec{a}_{\overline{I}}).
\end{align*}
Applying the induction hypothesis, this simplifies to
\begin{align*}
&\Big( \sum_{i=0}^n a_i \Big) \cdot
\Big(a_0 b_0 + a_1 b_0 + a_0 \cdot \sum_{j=2}^n b_j \Big) 
\cdot h(a_0+a_1+a_2,a_3,\ldots,a_n) \\
&\quad+ b_{n+1} \cdot
\Big(a_0^2 + a_1 a_0 + a_0 \cdot \sum_{j=2}^n a_j \Big)
\cdot h(a_0+a_1+a_2,a_3,\ldots,a_n) \\
&= \Big( \sum_{i=0}^n a_i \Big)
\cdot \Big(a_0 b_0 + a_1 b_0 + a_0 \cdot \sum_{j=2}^n b_j \Big) \cdot 
h(a_0+a_1+a_2,a_3,\ldots,a_n) \\
&\quad+ a_0b_{n+1} \cdot
\Big( \sum_{i=0}^n a_i \Big)
\cdot h(a_0+a_1+a_2,a_3,\ldots,a_n) \\
&=
\Big(a_0 b_0 + a_1 b_0 + a_0 \cdot \sum_{j=2}^{n+1} b_j \Big)
\cdot
\Big( \sum_{i=0}^n a_i \Big)
\cdot
h(a_0+a_1+a_2,a_3,\ldots,a_n) \\
&=
\Big(a_0 b_0 + a_1 b_0 + a_0 \cdot \sum_{j=2}^{n+1} b_j \Big)
\cdot
h(a_0+a_1+a_2,a_3,\ldots,a_n,a_{n+1}),
\end{align*}
which completes the proof.
\end{proof}

Generalizing the argument from the proof of Lemma~\ref{lem:aux-id2}, we present a more complicated convolution identity for the polynomial $g(t; \vec{a})$.

\begin{theorem}\label{theorem_convolution_identity_for_g3}
For all $n \geq 2$ and all real numbers $a_{0},a_{1},\ldots,a_{n}$, we have
\begin{align*}
& g(t;(0,a_{0}+a_{1}+a_{2},a_{3},\ldots,a_{n}))
\cdot \left(a_0 \cdot (a_0+a_1+t)+\left(a_0+\frac{t}{2}\right)
\cdot (a_2+\cdots+a_n)\right) \\
= &
\sum_{\substack{I \subseteq [0,n] \\ 0 \in I, 1 \notin I}} \Big(\sum_{i \in I} a_i \Big) \cdot g(t;\vec{a}_I) \ast g(t;\vec{a}_{\overline{I}}).
\end{align*}
\end{theorem}

Similarly to Remark~\ref{remark_n=1_first}, we have
\begin{remark}
{\rm
If we interpret $g(t; (0, a_0+a_1+a_2,a_3,\ldots,a_n))$ as $t/(a_0+a_1+t)$ for $n = 1$ (which is consistent with $(a_0+a_1+t) \cdot g(t; (0, a_0+a_1+a_2,a_3,\ldots,a_n)) = g(t; (0, a_0+a_1,a_2,\ldots,a_n))$ for $n \geq 2$), then the identity holds even in this case.
}
\end{remark}

\begin{proof}[Proof of Theorem~\ref{theorem_convolution_identity_for_g3}.]
The proof is similar to that of 
Theorem~\ref{theorem_convolution_identity_for_g}.
The sum on the right is by definition
\begin{align*}
\sum_{\substack{I \subseteq [0,n] \\ 0 \in I, 1 \notin I}} \Big(\sum_{i \in I} a_i \Big) \cdot 
g(t;\vec{a}_I) \ast g(t;\vec{a}_{\overline{I}})
& =
\sum_{\substack{I \subseteq [0,n] \\ 0 \in I, 1 \notin I}}
\int_{0}^{t} \Big(\sum_{i \in I} a_i \Big) \cdot 
g(\tau;\vec{a}_I) \cdot g(t-\tau;\vec{a}_{\overline{I}})\,d\tau \\
& =
\int_{0}^{t}
\sum_{\substack{I \subseteq [0,n] \\ 0 \in I, 1 \notin I}} \Big(\sum_{i \in I} a_i \Big) \cdot
g(\tau;\vec{a}_I) \cdot g(t-\tau;\vec{a}_{\overline{I}})\,d\tau .
\end{align*}
Let us write $\vec{a}^{t,\tau} = (a_{0}+\tau,a_{1}+t-\tau,a_{2},\ldots,a_{n})$. Then the integrand becomes
\begin{align*}
\sum_{\substack{I \subseteq [0,n] \\ 0 \in I, 1 \notin I}} \Big(\sum_{i \in I} a_i \Big) \cdot 
g(\tau;\vec{a}_I) \cdot g(t-\tau;\vec{a}_{\overline{I}})
& = 
\sum_{\substack{I \subseteq [0,n] \\ 0 \in I, 1 \notin I}} \Big(\sum_{i \in I} a_i \Big) \cdot 
h(\vec{a}^{t,\tau}_I) \cdot h(\vec{a}^{t,\tau}_{\overline{I}}),
\end{align*}
which equals
$$\left(a_0 \cdot (a_0+a_1+t)
+(a_0+\tau) \cdot (a_2+\cdots+a_n)\right)
\cdot h(a_{0}+a_{1}+a_{2}+t,a_{3},\ldots,a_{n})$$
by Lemma~\ref{lem:aux-id2}
using the two substitutions
$(b_0, \ldots, b_n) \leftarrow (a_0, \ldots, a_n)$
and
$(a_0, \ldots, a_n) \leftarrow (a_{0}+\tau,a_{1}+t-\tau,a_{2},\ldots,a_{n})$.
Thus we conclude with
\begin{align*}
& \sum_{\substack{I \subseteq [0,n] \\ 0 \in I, 1 \notin I}} \Big(\sum_{i \in I} a_i \Big) \cdot 
g(t;\vec{a}_I) \ast g(t;\vec{a}_{\overline{I}}) \\
&=
h(a_{0}+a_{1}+a_2+t,a_{3},\ldots,a_{n})
\cdot \left(a_0t \cdot (a_0+a_1+t)
+\left(a_0t+\frac{1}{2}t^2\right) \cdot (a_2+\cdots+a_n)\right) \\
&=
g(t;(0,a_{0}+a_{1}+a_{2},a_{3},\ldots,a_{n}))
\cdot \left(a_0 \cdot (a_0+a_1+t)
+\left(a_0+\frac{t}{2}\right) \cdot (a_2+\cdots+a_n)\right),
\end{align*}
proving the theorem.
\end{proof}

We focus now on the first car.

\begin{theorem}
\label{thm:firstcar_wants}
Fix the vector of car lengths $(a_0,a_1,\dots,a_n)$ and the street length $t \geq \sum_{i=0}^n a_i$, and take $(x_1, \dots, x_n)$ uniformly from the set of all continuous $\vec{a}$-parking sequences.
The expected value of where the first car~$C_1$ would like to park is
\begin{align*}
\frac{a_0^2 \cdot (t-a_2-\cdots-a_n)+2a_0t \cdot (t-a_0-\cdots-a_n)+t \cdot (t-a_0-\cdots-a_n)^2}
{2(t-a_1-\cdots-a_n) \cdot (t-a_2-\cdots-a_n)}.
\end{align*}
The expected value of where the car $C_1$ parks is
\begin{align*}
\frac{2a_0^2 \cdot (t-a_2-\cdots-a_n)+2a_0t \cdot (t-a_0-\cdots-a_n)+t \cdot (t-a_0-\cdots-a_n)^2}
{2(t-a_1-\cdots-a_n) \cdot (t-a_2-\cdots-a_n)}.
\end{align*}
\end{theorem}

\begin{remark}
{\rm
We may interpret $n=1$ as a special case of this general theorem. Taking $a_2=\cdots=a_n=0$, the expected value of where $C_1$ wants to park is $(t-a_1)/2$, and the expected value of where $C_1$ parks is $(t-a_1)/2+a_0^2/(2(t-a_1)).$
}
\end{remark}

\begin{remark}
{\rm
For the special case where $t = \sum_{i=0}^n a_i$, the expected value of where $C_1$ wants to park is $a_0/2$, and the expected value of where $C_1$ parks is $a_0$. See more discussions about this special case in Remark~\ref{rk:special}.}
\end{remark}

\begin{proof}[Proof of Theorem~\ref{thm:firstcar_wants}.]
To take $(x_1, \dots, x_n)$ uniformly from the set of all continuous $\vec{a}$-parking sequences, we take $(x_1, \dots, x_n)$ iid (independent, identically distributed) from the uniform distribution on $[0, t)$ conditioning on the sequence being in the parking set $\PS(t; a)$.

We argue as in the proof of Proposition~\ref{proposition_recursion}. If the desired position of $C_1$ is $x<a_0$, then it will park at $y=a_0$. The associated contributions to parking preference and parking outcome are respectively
\begin{align}
\label{expectation_first_term}
\int_0^{a_0} \tau \cdot
f(t; (a_{0}+a_{1}, a_{2},\ldots,a_{n})) d\tau 
& =
\frac{a_{0}^{2}}{2} \cdot
f(t; (a_{0}+a_{1}, a_{2},\ldots,a_{n})) ,  
\\
\int_0^{a_0} a_0 \cdot f(t; (a_{0}+a_{1}, a_{2},\ldots,a_{n})) d\tau
& =
a_{0}^{2} \cdot
f(t; (a_{0}+a_{1}, a_{2},\ldots,a_{n}))
.
\end{align}
If the desired position of $C_1$ is $x \geq a_0$, then it will park at the desired spot $y=x$. The associated contributions to parking preference and parking outcome are the same,
\begin{align}\label{expectation_second_term}
\sum_{\substack{I \subseteq [0,n] \\ 0 \in I, 1 \notin I}}
\int_{a_0}^t \tau \cdot f(\tau; \vec{a}_{I})
\cdot f(t-\tau; \vec{a}_{\overline{I}}) d\tau. 
\end{align}
Note that $f(\tau; \vec{a}_{I})$ in the above expression is $0$ when $\tau$ is less than $a_{0}$, and we may extend the lower bound of the integral to $0$ and write the result as a convolution of $tf(t; \vec{a}_{I})$ and $f(t; \vec{a}_{\overline{I}})$ for each valid subset~$I$.

Now summing the two expressions~\eqref{expectation_first_term}
and~\eqref{expectation_second_term}
and dividing by the normalizing factor $f(t; \vec{a})$ yield the expectation.
The expected value of where $C_1$ wants to park is
\begin{align}
\label{expectation_first_term_full}
\frac{1}{f(t; \vec{a})}\left(\frac{a_0^2}{2} \cdot f(t; (a_{0}+a_{1}, a_{2},\ldots,a_{n}))
+
\sum_{\substack{I \subseteq [0,n] \\ 0 \in I, 1 \notin I}}
\left(t\cdot f(t; \vec{a}_{I})\right) \ast f(t; \vec{a}_{\overline{I}}) \right).
\end{align}
The expected value of where $C_1$ parks is
\begin{align}\label{expectation_second_term_full}
\frac{1}{f(t; \vec{a})}\left(a_0^2 \cdot f(t; (a_{0}+a_{1}, a_{2},\ldots,a_{n}))
+
\sum_{\substack{I \subseteq [0,n] \\ 0 \in I, 1 \notin I}}
\left(t\cdot f(t; \vec{a}_{I})\right) \ast f(t; \vec{a}_{\overline{I}}) \right).
\end{align}

We proceed to simplify
the two expressions~\eqref{expectation_first_term_full}
and~\eqref{expectation_second_term_full}.
By Theorem~\ref{thm:main1} we note 
\begin{align}
\label{eq:mid1}
\frac{f(t; (a_{0}+a_{1}, a_{2},\ldots,a_{n}))}{f(t; \vec{a})}=\frac{1}{t-a_1-\cdots-a_n}.
\end{align}
We further have
\begin{align}
&
\frac{1}{f(t; \vec{a})}
\cdot
\sum_{\substack{I \subseteq [0,n] \\ 0 \in I, 1 \notin I}}
\left(t\cdot f(t; \vec{a}_{I})\right) \ast f(t; \vec{a}_{\overline{I}}) \notag \\
= &
\frac{1}{f(t; \vec{a})}
\cdot
\sum_{\substack{I \subseteq [0,n] \\ 0 \in I, 1 \notin I}}
\left( u_{\sum_{i \in I} a_{i}}(t)
\cdot t \cdot 
g\left(t - \sum_{i \in I} a_{i}; \vec{a}_{I}\right)\right)
\ast
\left( u_{\sum_{i \in \overline{I}} a_{i}}(t)
\cdot
g\left(t - \sum_{i \in \overline{I}} a_{i}; \vec{a}_{\overline{I}}\right)\right) \notag \\
= &
\left.
\frac{1}{g(t; \vec{a})}
\cdot 
\left(
\sum_{\substack{I \subseteq [0,n] \\ 0 \in I, 1 \notin I}}
\left(t\cdot g(t; \vec{a}_{I})\right)
\ast
g(t; \vec{a}_{\overline{I}})
+ \sum_{\substack{I \subseteq [0,n] \\ 0 \in I, 1 \notin I}}
\left(\sum_{i \in I} a_{i}\right) \cdot g(t; \vec{a}_{I})
\ast
g(t; \vec{a}_{\overline{I}})
\right)
\right|_{t \leftarrow t - a_{0} - \cdots - a_{n}} \notag \\
= &
\left.
\frac{1}{g(t; \vec{a})}
\cdot
\left(g(t;(0,a_{0}+a_{1}+a_{2},a_{3},\ldots,a_{n}))
\cdot
\left(a_0 \cdot (a_0+a_1+t)+\left(a_0+\frac{t}{2}\right)
\cdot (a_2+\cdots+a_n)\right) \right.\right. \notag \\
& \hspace{4cm}
\left. \left.+\frac{1}{2} t\cdot g(t;(0,a_{0}+a_{1},a_{2},\ldots,a_{n}))\right)
\right|_{t \leftarrow t - a_{0} - \cdots - a_{n}} \notag \\
= &
\frac{(t-a_0-\cdots-a_n) \cdot (2a_0t+(t-a_0-\cdots-a_n) \cdot (a_2+\cdots+a_n))}
{2(t-a_1-\cdots-a_n) \cdot (t-a_2-\cdots-a_n)}
+
\frac{(t-a_0-\cdots-a_n)^2}{2(t-a_1-\cdots-a_n)} \notag \\
= &
\frac{2a_0t \cdot (t-a_0-\cdots-a_n)
+ t \cdot (t-a_0-\cdots-a_n)^2}
{2(t-a_1-\cdots-a_n) \cdot (t-a_2-\cdots-a_n)},
\label{eq:mid2}
\end{align}
where the first step is by Theorem~\ref{thm:main1}, the second step is equation~\eqref{equation_shift_and_Heaviside}, the third step is due to Theorems~\ref{theorem_convolution_identity_for_g} (with $\phi(t) = t$)
and~\ref{theorem_convolution_identity_for_g3},
and the later steps are simply by definition of the polynomial~$g$.
Combining equations~\eqref{eq:mid1} and~\eqref{eq:mid2}, the statement follows.
\end{proof}

\begin{remark}\label{rk:first}
{\rm
Implicitly, the proof of the previous theorem also shows that the probability that the first car does not park in its desired spot is $a_0/(t-a_1-\cdots - a_n)$.
}
\end{remark}

\section{Distribution of the last car}
\label{sec:dist_last}

In this section, we move our attention to the last car.

\begin{theorem}\label{thm:dist_last_car}
Fix the vector of car lengths $(a_0,a_1,\dots,a_n)$ and the street length $t \geq \sum_{i=0}^n a_i$, and take $(x_1, \dots, x_n)$ uniformly from the set of all continuous $\vec{a}$-parking sequences. Then the last car $C_n$'s desired spot $x_n$ is equal in distribution to a uniformly distributed random variable on the interval $[0,t-a_n]$.
\end{theorem}

\begin{proof}
Let $F(t;\vec{a};x)$ be the volume of the parking set $\PS(t;\vec{a})$ restricted to the region where $x_n \leq x$. What we want to show is that
$F(t;\vec{a};x)/f(t;\vec{a})$
is the cumulative distribution function of the uniform
distribution on $[0,t-a_n]$. In other words, we claim that
\begin{equation}\label{eq:cdf-three_cases}
F(t;\vec{a};x) = f(t;\vec{a}) \cdot \begin{cases} 0 & x \leq 0, \\ x/({t-a_n}) & 0 < x < t-a_n, \\ 1 &  x \geq t-a_n. \end{cases}
\end{equation}
To simplify notation, we use the abbreviation 
\begin{equation}\label{eq:U-defi}
U_{b}(x) = \begin{cases} 0 & x \leq 0, \\ x & 0 < x < b, \\ b & x \geq b, \end{cases}
\end{equation}
so that 
$F(t;\vec{a};x)$
can be written as
$$F(t;\vec{a};x) = f(t;\vec{a}) \cdot \frac{U_{t-a_n}(x)}{t-a_n}.$$
The first case and the third case in~\eqref{eq:cdf-three_cases} are both trivial, so we only have to verify the middle case where $0 < x < t - a_n$. This is done by induction on $n$. For $n=1$, the statement is clearly true.

Extending the argument in
Proposition~\ref{prop:recursion}
yields the recursion
\begin{align}\label{eq:recursion}
F(t; \vec{a}; x) &= a_{0} \cdot F(t; (a_{0}+a_{1}, a_{2},\ldots,a_{n}); x) + \sum_{\substack{I \subseteq [0,n] \\ 0,n \in I; 1 \notin I}}
\int_0^t F(\tau; \vec{a}_{I}; x) \cdot f(t-\tau ; \vec{a}_{\overline{I}}) \,d\tau \notag \\
&\qquad + \sum_{\substack{I \subseteq [0,n] \\ 0 \in I; 1,n \notin I}}
\int_0^t f(\tau; \vec{a}_{I}) \cdot F(t-\tau; \vec{a}_{\overline{I}}; x-\tau) \,d\tau.
\end{align}
Since $F(t;\vec{a};x)$ is continuous as a function of $x$ and we already know its values for $x = 0$ and $x = t-a_n$, it suffices to show that it is a linear function on the interval $(0,t-a_n)$. The first term is linear on this interval by the induction hypothesis. For the remaining part, we combine the terms in the two sums by forming pairs. For the simplifications that follow, we need the following identity that follows readily from Theorem~\ref{thm:main1}: for every index set $J \subseteq [0,n-1]$, we have
$$f(t;\vec{a}_{J \cup \{n\}})
=
(t-a_n) \cdot f(t-a_n;\vec{a}_J).$$
Now, for a set $J \subseteq [0,n-1]$ such that $0 \in J$ and $1 \notin J$, we consider the term corresponding to $I = J \cup \{n\}$ in the first sum and the term corresponding to $I = J$ in the second sum. By the induction hypothesis, the former is
\begin{align*}
\int_0^t F(\tau; \vec{a}_{J \cup \{n\}}; x) \cdot f(t-\tau ; \vec{a}_{\overline{J}}) \,d\tau &= \int_0^t f(\tau; \vec{a}_{J \cup \{n\}}) \cdot \frac{U_{\tau-a_n}(x)}{\tau-a_n} \cdot f(t-\tau; \vec{a}_{\overline{J}}) \,d\tau \\
&= \int_0^t f(\tau-a_n; \vec{a}_{J}) f(t-\tau ; \vec{a}_{\overline{J}}) \cdot U_{\tau-a_n}(x) \,d\tau.
\end{align*}
The latter is
\begin{align*}
\int_0^t f(\tau; \vec{a}_{J}) \cdot F(t-\tau; \vec{a}_{\overline{J} \cup \{n\}}; x-\tau) \,d\tau
&=
\int_0^t f(\tau; \vec{a}_{J}) \cdot f(t-\tau; \vec{a}_{J \cup \{n\}}) \cdot \frac{U_{t-\tau-a_n}(x-\tau)}{t-\tau-a_n}  \,d\tau \\
&=
\int_0^t f(\tau; \vec{a}_{J}) \cdot f(t-\tau-a_n; \vec{a}_{\overline{J}}) \cdot U_{t-\tau-a_n}(x-\tau) \,d\tau.
\end{align*}
In the first integral, let us substitute $\tau - a_n = u$.  In the second integral, we simply replace $\tau$ by~$u$. Observe that in both cases, the integrand is $0$ if either $u < \underline{u}(J) = \sum_{j \in J} a_j$ or $u > \overline{u}(J) = t - a_n - \sum_{j \in \overline{J}} a_j$. So the sum of the two is
\begin{equation}\label{eq:sumoftwo}
\int_{\underline{u}(J)}^{\overline{u}(J)}
f(u; \vec{a}_{J}) \cdot f(t-u-a_n; \vec{a}_{\overline{J}}) \cdot \big(U_{u}(x) + U_{t-u-a_n}(x-u) \big)\,du.
\end{equation}
Recall that we are assuming $0 < x < t - a_n$. Thus for both $U_{u}(x)$ and $U_{t-u-a_n}(x-u)$, one of the cases in~\eqref{eq:U-defi} does not apply, and we have
$$U_{u}(x) = \begin{cases} x & x < u, \\ u & x \geq u, \end{cases} \qquad \text{and} \qquad U_{t-u-a_n}(x-u) = \begin{cases} 0 & x < u, \\ x-u & x \geq u. \end{cases}$$
This means that the sum of the two is in fact equal to $x$, so~\eqref{eq:sumoftwo} reduces to
$$x \cdot \int_{\underline{u}(J)}^{\overline{u}(J)} f(u; \vec{a}_{J}) \cdot f(t-u-a_n; \vec{a}_{\overline{J}}) \,du.$$
But this shows that $F(t; \vec{a}; x)$ is indeed linear in $x$ for $x \in (0,t-a_n)$, which completes our proof.
\end{proof}

\begin{remark}\label{rk:special}
{\rm
In the case where $t = \sum_{i=0}^n a_i$ (i.e., the length of the street is precisely equal to the sum of the lengths of the cars, so that no gaps remain if the cars park successfully), the set of possible spots where a car can park is discrete. As a consequence, the only values of $x_1$ that contribute a positive quantity to the volume are in the interval $[0,a_0]$. By the same argument, only the values of $x_2$ in the interval $[0,a_0+a_1]$ make a positive contribution, and so on. In this case, the cars park almost surely in the order of arrival (other scenarios are possible, for example with $x_1 = a_0 + a_2$ and $x_2 \in [0,a_0]$, but those have probability $0$). Moreover, the intended position of the $i$th car is in distribution equal to a uniformly distributed random variable on $[0,a_0 + \cdots + a_{i-1}]$.
}
\end{remark}

Theorem~\ref{thm:dist_last_car} says that the last car $C_n$'s desired spot $x_n$ is equal in distribution to a uniformly distributed random variable on the interval $[0,t-a_n]$, which intuitively implies that the $(n-1)$-dimensional volume of the parking set conditioned on the choice $x_n=x$ where $x\in [0, t-a_n]$ is constant. Nevertheless, this is not technically correct unless proved, since marginal densities are only unique almost everywhere and we are conditioning on an event of probability $0$ when we fix $C_n$'s preference. In the following we show that this intuition indeed holds true.

\begin{theorem}\label{thm:density_last_car}
Fix the vector of car lengths $(a_0,a_1,\dots,a_n)$ and the street length $t \geq \sum_{i=0}^n a_i$, and take $(x_1, \dots, x_n)$ uniformly from the set of all continuous $\vec{a}$-parking sequences. Then the $(n-1)$-dimensional volume of the parking set conditioned on the choice $x_n$ of car $C_n$ identically equals $f(t; \vec{a}) / (t-a_n)$ on the interval $[0,t-a_n]$.
\end{theorem}

\begin{proof}
We follow a similar line of reasoning as in the proof of
Theorem~\ref{thm:dist_last_car} and highlight the key steps.
Let $G(t;\vec{a};x)$ be the volume of the parking set $\PS(t;\vec{a})$ restricted to the region where $x_n=x \in [0, t-a_n]$.
By Theorem~\ref{thm:dist_last_car}
(and particularly, equation~\eqref{eq:cdf-three_cases}), it suffices to show that $G(t;\vec{a};x)$ is a constant function on the interval $[0,t-a_n]$. For $n=1$, the statement is clearly true. By Proposition~\ref{prop:recursion},
for $0 \leq x \leq t-a_n$, we have the recursion
\begin{align*}
G(t; \vec{a}; x) &= a_{0} \cdot G(t; (a_{0}+a_{1}, a_{2},\ldots,a_{n}); x) + \sum_{\substack{I \subseteq [0,n] \\ 0,n \in I; 1 \notin I}}
\int_0^t G(\tau; \vec{a}_{I}; x) \cdot f(t-\tau ; \vec{a}_{\overline{I}}) \,d\tau \\
&\qquad + \sum_{\substack{I \subseteq [0,n] \\ 0 \in I; 1,n \notin I}}
\int_0^t f(\tau; \vec{a}_{I}) \cdot G(t-\tau; \vec{a}_{\overline{I}}; x-\tau) \,d\tau.
\end{align*}
The first term is constant on $[0,t-a_n]$ by the induction hypothesis. For the remaining part, we combine the terms in the two sums by forming pairs as in the proof of Theorem~\ref{thm:dist_last_car}. The same simplification argument goes through once we replace the (non-normalized) cumulative distribution function $U$ (equation~\eqref{eq:U-defi}) with the indicator function $\chi$, where
\begin{equation}\label{eq:I-defi}
\chi_{b}(x) = \begin{cases} 1 & 0 \leq  x \leq b, \\ 0 & \text{otherwise}. \end{cases}
\end{equation}
For a set $J \subseteq [0,n-1]$ such that $0 \in J$ and $1 \notin J$, the corresponding end result for the sum of the two is thus
\begin{align*}
&\int_{\underline{u}(J)}^{\overline{u}(J)}
f(u; \vec{a}_{J}) \cdot
f(t-u-a_n; \vec{a}_{\overline{J}}) \cdot
\big(\chi_{u}(x) + \chi_{t-u-a_n}(x-u) \big)\,du \\
=&
\int_{\underline{u}(J)}^{\overline{u}(J)}
f(u; \vec{a}_{J}) \cdot
f(t-u-a_n; \vec{a}_{\overline{J}}) \,du.
\end{align*}
This shows that $G(t; \vec{a}; x)$ is indeed constant for $x \in [0,t-a_n]$, which completes our proof.
\end{proof}

\begin{remark}\label{rk:generic_car}
{\rm
For general $i$, it is not always true that the $i$th car $C_i$'s desired spot $x_i$ is equal in distribution to a uniformly distributed random variable on the interval $[0, t-a_i]$. Let $F_i(t;\vec{a};x)$ denote dthe volume of the parking set $\PS(t;\vec{a})$ restricted to the region where $x_i \leq x$. For $n \geq 2$ and $2\leq i\leq n$, the recursion (\ref{eq:recursion}) still holds, but the base case for this recursion fails.

While the base case concerning $x_1$ where $n=1$ is trivially true, as argued in Proposition~\ref{prop:recursion}, the base case concerning $x_1$ where $n=2$ is quite different from a uniformly distributed random variable on $[0, t-a_1]$. See Figure~\ref{fig:parking_set}.

This base case difference from the uniform distribution has a cascading effect for larger $n$. See for example Theorem~\ref{thm:firstcar_wants}. Indeed, simulation shows that it is not even always true that $G_i(t;\vec{a};x)$, the $(n-1)$-dimensional volume of the parking set conditioned on the choice $x_i$ of car $C_i$, is a continuous function in $x_i$ on the interval $[0, t-a_i]$, let alone a constant function.
}
\end{remark}

\section{Integer parking sequences}
\label{sec:integer}
In the following, we assume that all car lengths $a_i$ as well as the length of the street $t$ are integers. If all coordinates $x_i$ of the $\vec{a}$-parking sequence are integers, then all cars eventually park in integer positions. We are interested in the number of these integer parking sequences. In~\cite{Ehrenborg_Happ_trailer}, it was shown in the special case $t = \sum_{i=0}^n a_i$ that the number of integer $\vec{a}$-parking sequences is
given by the product
\begin{equation}\label{eq:int_ps}
(a_0+1) \cdot (a_0 + a_1+n) \cdot (a_0+a_1+a_2+n-1) \cdots (a_0+a_1+\cdots+a_{n-1}+2).
\end{equation}
The proof makes use of a multi-parameter convolution identity due to Strehl~\cite{Strehl}. For this, we need some notation. Let $\vec{x} = (x_{i,j})_{1 \leq i < j}$ and $\vec{y} = (y_j)_{j \geq 1}$ be two infinite sets of parameters. For every finite subset $A$ of the positive integers and a positive integer $a$, we define the two sums
$$\vec{x}_{>a}^A = \sum_{j \in A, j > a} x_{a,j} \qquad \text{and} \qquad  \vec{y}_{\leq a}^A = \sum_{j \in A, j \leq a} y_j.$$
Now we can define the polynomials
$$T_A(\vec{x},\vec{y};z) = z \cdot \prod_{a \in A - \max(A)} (z + \vec{y}_{\leq a}^A + \vec{x}_{>a}^A).$$
For $A = \emptyset$, we set $T_{\emptyset}(\vec{x},\vec{y};z) = 1$. With this definition, the expression in~\eqref{eq:int_ps} can be written (with $[n]=\{1, 2, \dots, n\}$, $\vec{1} = (1,1,\ldots)$, and $\vec{a}_\infty = (a_1,a_2,\ldots)$) as
$$T_{[n]}(\vec{1},\vec{a}_\infty;a_0+1).$$
We now generalize this expression to arbitrary street lengths:

\begin{theorem}
\label{thm:integer_pf}
Let $a_1,a_2,\ldots,a_n$ and $t$ be positive integers,
and let $a_0$ be a nonnegative integer.
Set $\vec{a}=(a_0, a_1, \dots, a_n)$.
The number of integer $\vec{a}$-parking sequences for cars of lengths $a_1,a_2,\ldots,a_n$ with a trailer of length $a_0$ on a street of length $t$ is
\begin{align*}
N(t; \vec{a})
&=
u_{a_{0}+a_{1}+\cdots+a_{n}}(t) \cdot T_{[n]} \Big(\vec{1},\vec{a}_\infty;t + 1 - \sum_{i=1}^n a_i \Big) \\
&=
u_{a_{0}+a_{1}+\cdots+a_{n}}(t) \cdot
\Big(t + 1 - \sum_{i=1}^n a_i \Big) \cdot
\prod_{j=2}^n \Big(t + 1 - \sum_{i=j}^n (a_i-1) \Big).
\end{align*}
\end{theorem}

Note that this reduces to the expression~\eqref{eq:int_ps}
in the case $t = \sum_{i=0}^n a_i$.

\begin{proof}[Proof of Theorem~\ref{thm:integer_pf}.]
We use induction on $d = t - a_0 - a_1 - \cdots - a_n$, which is the total length of the gaps left when all cars have parked. For $d < 0$, there is obviously no way for the cars to park. For $d=0$, the statement is precisely the theorem given in~\cite{Ehrenborg_Happ_trailer}. For the induction step, we classify integer parking functions according to the last gap that is left when all cars have parked (for $d > 0$, there has to be at least one gap). Letting $I$ be the indices of the cars that park before the gap and thus $\overline{I} = [n] \setminus I$ the indices of the cars that park after the gap, the street can be split into a part of length $\sum_{i \in \overline{I}} a_i$ after the gap and a part of length $t - 1 - \sum_{i \in \overline{I}} a_i$ before the gap, on which $\vec{a}$-parking sequences can be chosen independently. Thus we have the recursion
$$N(t; \vec{a}) = \sum_{I \subseteq [n]} N \Big(t - 1 - \sum_{i \in \overline{I}} a_i; a_0,\vec{a}_I \Big)
\cdot
N \Big(\sum_{i \in \overline{I}} a_i; 0,\vec{a}_{\overline{I}} \Big).$$
By the induction hypothesis, this becomes, in terms of the polynomials $T_A(\vec{x},\vec{y};z)$,
$$N(t; \vec{a}) = 
\sum_{I \subseteq [n]} T_{I}\Big(\vec{1},\vec{a}_\infty; t - \sum_{i=1}^n a_i \Big)
\cdot
T_{\overline{I}} (\vec{1}, \vec{a}_\infty; 1).$$
Observe here that the Heaviside functions evaluate to $1$ for both factors and can thus be removed. 
The polynomials $T_A(\vec{x},\vec{y};z)$ are known to satisfy the convolution identity (\cite[Equation (7)]{Strehl}, see also~\cite[Equation (3.1)]{Ehrenborg_Happ_trailer})
$$T_A(\vec{x},\vec{y};z+w)
=
\sum_{B \mathbin{\dot{\cup}} C}
T_B(\vec{x},\vec{y};z) \cdot T_C(\vec{x},\vec{y};w),$$
so we obtain
$$N(t; \vec{a}) = T_{[n]} \Big(\vec{1}, \vec{a}_\infty; t +1 - \sum_{i=1}^n a_i \Big),$$
completing the induction.
\end{proof}

\begin{remark}
{\rm 
With the introduction of the Strehl polynomials $T_A(\vec{x},\vec{y};z)$, the formula in Theorem~\ref{thm:main1} may be alternatively written as
$$f(t; \vec{a})=u_{a_{0}+a_{1}+\cdots+a_{n}}(t) \cdot
T_{[n]}\Big(\vec{0}, \vec{a}_\infty; t-\sum_{i=1}^n a_i\Big),$$
where $\vec{0}=(0, 0, \dots)$ and $\vec{a}_\infty=(a_1, a_2, \dots)$.

Let us compare this generic continuous setting with the restricted integer setting. As in the proof of Theorem~\ref{thm:integer_pf}, we set $d = t - a_0 - a_1 - \cdots - a_n$ to be the total length of the gaps left when all cars have parked. Here $d$ is a real number, not necessarily an integer. For $d < 0$, there is obviously no way for the cars to park. For the base case $d=0$, the formula could be alternatively proved using the convolution identity in~\cite{Ehrenborg_Happ_trailer} with minor modifications. However, now that we are working with real numbered gaps, the recursion becomes
$$f(t; \vec{a})
=
\sum_{I \subseteq [n]}
f \Big(t - \sum_{i \in \overline{I}} a_i; a_0,\vec{a}_I \Big)
\cdot
f \Big(\sum_{i \in \overline{I}} a_i; 0,\vec{a}_{\overline{I}} \Big).$$
As shown in the base case, the multiplicative factor $f \Big(\sum_{i \in \overline{I}} a_i; 0,\vec{a}_{\overline{I}} \Big)$ vanishes unless $\overline{I}$ is the empty set, so the induction step does not contribute anything useful. Our earlier proof of the main theorem can thus not be replaced by this new method.

That being said, we note that the formulas in both Theorems~\ref{thm:main1} and~\ref{thm:integer_pf} are independent of $a_0$ (except for the Heaviside factor). It would be interesting to have a bijective proof of this fact.}
\end{remark}

\begin{proposition}
\label{prop:Ehrhart}
Let $a_1,a_2,\ldots,a_n$ and $t$ be positive integers,
and let $a_0$ be a nonnegative integer.
Set $\vec{a}=(a_0, a_1, \dots, a_n)$.
The Ehrhart polynomial of the parking set
$\PS(t;\vec{a})$ is given by
\begin{align*}
|\lambda \cdot \PS(t;\vec{a}) \cap \Zzz^{n}|
& =
u_{a_{0}+a_{1}+\cdots+a_{n}}(t) \cdot
\Big(\lambda t + 1 - \sum_{i=1}^{n} \lambda a_i \Big) \cdot
\prod_{j=2}^{n}
\Big(\lambda t + 1 - \sum_{i=j}^{n} (\lambda a_i-1) \Big) .
\end{align*}
\end{proposition}
\begin{proof}
We use the fact that 
$|\PS(t;\vec{a}) \cap \Zzz^{n}| = N(t;\vec{a})$.
Hence the Ehrhart polynomial
of the parking set $\PS(t;\vec{a})$
is given by
$|\PS(\lambda t; \lambda\vec{a}) \cap \Zzz^{n}|
=
N(\lambda t; \lambda \vec{a})$,
which by Theorem~\ref{thm:integer_pf}
yields the right-hand side of the proposition.
\end{proof}

By considering the coefficient of $\lambda^{n}$
we obtain the volume of the parking set:
\begin{align*}
u_{a_{0}+a_{1}+\cdots+a_{n}}(t) \cdot
\Big(t - \sum_{i=1}^{n} a_i \Big) \cdot
\prod_{j=2}^{n}
\Big(t - \sum_{i=j}^{n} a_i \Big) 
& =
u_{a_{0}+a_{1}+\cdots+a_{n}}(t) \cdot
\prod_{j=1}^{n}
\Big(t - \sum_{i=j}^{n} a_i \Big) ,
\end{align*}
yielding a different proof of
Theorem~\ref{thm:main1}
in the case when $t$ and $a_{0}$ through $a_{n}$
are integers.

\section*{Acknowledgements}

This work was partially supported by two grants from the
Simons Foundation
(Simons Collaboration Grant for Mathematics 854548 to Richard Ehrenborg and Simons Travel Support for Mathematicians Grant 00007227 to Mei Yin) and a grant from the Swedish research council (VR) (2022-04030 to Stephan Wagner). The authors thank Richard Stanley for helpful discussions.

\newcommand{\journal}[6]{{\sc #1,} #2, {\it #3} {\bf #4} (#5), #6.}
\newcommand{\book}[4]{{\sc #1,} ``#2,'' #3, #4.}
\newcommand{\bookf}[5]{{\sc #1,} ``#2,'' #3, #4, #5.}
\newcommand{\arxiv}[3]{{\sc #1,} #2, {\tt #3}.}
\newcommand{\thesis}[4]{{\sc #1,} ``#2,'' Doctoral dissertation, #3,~#4.}
\newcommand{\preprint}[3]{{\sc #1,} #2, preprint {(#3)}.}
\newcommand{\preparation}[2]{{\sc #1,} #2, in preparation.}
\newcommand{\toappear}[3]{{\sc #1,} #2, to appear in {\it #3}.}

\bibliographystyle{plain}
\bibliography{bibliography.bib}

\begin{thebibliography}{10}

\bibitem{AY2021}
Ayomikun Adeniran and Catherine Yan.
\newblock On increasing and invariant parking sequences.
\newblock {\em Australas. J. Combin.}, 79:167--182, 2021.

\bibitem{Baryshnikov}
Yuliy Baryshnikov and Alexander Gnedin.
\newblock Counting intervals in the packing process.
\newblock {\em Ann. Appl. Probab.}, 11(3):863--877, 2001.

\bibitem{Bertoin2004}
Jean Bertoin.
\newblock Random covering of an interval and a variation of {K}ingman's coalescent.
\newblock {\em Random Structures Algorithms}, 25(3):277--292, 2004.

\bibitem{Bertoin2005}
Jean Bertoin and Grégory Miermont.
\newblock Asymptotics in {K}nuth’s parking problem for caravans.
\newblock {\em Random Structures Algorithms}, 29(1):38–55, 2005.

\bibitem{BrandtUnitInterval}
S.~Alex Bradt, Jennifer Elder, Pamela~E. Harris, Gordon~Rojas Kirby, Eva Reutercrona, Yuxuan Wang, and Juliet Whidden.
\newblock Unit interval parking functions and the {$r$}-{F}ubini numbers.
\newblock {\em Matematica}, 3(1):370--384, 2024.

\bibitem{kNaplesthroughCatalan}
Jo\~ao~Pedro Carvalho, Pamela~E. Harris, Gordon Rojas~Kirby, Nico Tripeny, and Andr\'es~R. Vindas-Mel\'endez.
\newblock Enumerating {$k$}-{N}aples parking functions through {C}atalan objects.
\newblock {\em Integers}, 24:Paper No. A44, 18 pages, 2024.

\bibitem{CL2002}
Philippe Chassaing and Guy Louchard.
\newblock Phase transition for parking blocks, {B}rownian excursion and coalescence.
\newblock {\em Random Structures Algorithms}, 21(1):76--119, 2002.

\bibitem{CM}
Philippe Chassaing and Jean-Fran\c{c}ois Marckert.
\newblock Parking functions, empirical processes, and the width of rooted labeled trees.
\newblock {\em Electron. J. Combin.}, 8(1):Paper No. R14, 19 pages, 2001.

\bibitem{ChenAssortments}
Douglas~M. Chen, Pamela~E. Harris, J.~Carlos Mart\'inez~Mori, Eric~J. Pab\'on-Cancel, and Gabriel Sargent.
\newblock Permutation invariant parking assortments.
\newblock {\em Enumer. Comb. Appl.}, 4(1):Paper No. S2R4, 25 pages, 2024.

\bibitem{bib:NaplesPF}
Alex Christensen, Pamela~E. Harris, Zakiya Jones, Marissa Loving, Andr\'es Ramos~Rodr\'{i}guez, Joseph Rennie, and Gordon Rojas~Kirby.
\newblock A generalization of parking functions allowing backward movement.
\newblock {\em Electron. J. Combin.}, 27(1):Paper No. P1.33, 20 pages, 2020.

\bibitem{Clay2016}
Matthew~P. Clay and N\'andor~J. Sim\'anyi.
\newblock R\'enyi's parking problem revisited.
\newblock {\em Stoch. Dyn.}, 16(2):Paper No. 1660006, 11 pages, 2016.

\bibitem{Coffman}
E.~G. Coffman, Jr., L.~Flatto, P.~Jelenkovi\'c, and B.~Poonen.
\newblock Packing random intervals on-line.
\newblock {\em Algorithmica}, 22(4):448--476, 1998.

\bibitem{colaric2020interval}
Emma Colaric, Ryan DeMuse, Jeremy~L. Martin, and Mei Yin.
\newblock Interval parking functions.
\newblock {\em Adv. in Appl. Math.}, 123:Paper No. 102129, 17 pages, 2021.

\bibitem{countingKnaples}
Laura Colmenarejo, Pamela~E. Harris, Zakiya Jones, Christo Keller, Andr\'{e}s Ramos~Rodr\'{\i}guez, Eunice Sukarto, and Andr\'{e}s~R. Vindas-Mel\'{e}ndez.
\newblock Counting {$k$}-{N}aples parking functions through permutations and the {$k$}-{N}aples area statistic.
\newblock {\em Enumer. Comb. Appl.}, 1(2):Paper No. S2R11, 16 pages, 2021.

\bibitem{CR}
Robert Cori and Dominique Rossin.
\newblock On the sandpile group of dual graphs.
\newblock {\em European J. Combin.}, 21(4):447--459, 2000.

\bibitem{DH}
Persi Diaconis and Angela Hicks.
\newblock Probabilizing parking functions.
\newblock {\em Adv. in Appl. Math.}, 89:125--155, 2017.

\bibitem{Ehrenborg_Happ}
Richard Ehrenborg and Alex Happ.
\newblock Parking cars of different sizes.
\newblock {\em Amer. Math. Monthly}, 123(10):1045--1048, 2016.

\bibitem{Ehrenborg_Happ_trailer}
Richard Ehrenborg and Alex Happ.
\newblock Parking cars after a trailer.
\newblock {\em Australas. J. Combin.}, 70:402--406, 2018.

\bibitem{Haiman}
Mark~D. Haiman.
\newblock Conjectures on the quotient ring by diagonal invariants.
\newblock {\em J. Algebraic Combin.}, 3(1):17--76, 1994.

\bibitem{MVP}
Pamela~E. Harris, Brian~M. Kamau, J.~Carlos Mart\'{\i}nez~Mori, and Roger Tian.
\newblock On the outcome map of {MVP} parking functions: permutations avoiding 321 and 3412, and {M}otzkin paths.
\newblock {\em Enumer. Comb. Appl.}, 3(2):Paper No. S2R11, 16 pages, 2023.

\bibitem{harris2025}
Pamela~E. Harris, Rodrigo Ribeiro, and Mei Yin.
\newblock Probabilistic $(m,n)$-parking functions.
\newblock {\em Electron. J. Combin.}, 32:Paper No. P4.39, 21 pages, 2025.

\bibitem{Janson}
Svante Janson.
\newblock Individual displacements for linear probing hashing with different insertion policies.
\newblock {\em ACM Trans. Algorithms}, 1(2):177--213, 2005.

\bibitem{KY}
Richard Kenyon and Mei Yin.
\newblock Parking functions: from combinatorics to probability.
\newblock {\em Methodol. Comput. Appl. Probab.}, 25(1):Paper No. 32, 30 pages, 2023.

\bibitem{bib:KW}
Alan~G. Konheim and Benjamin Weiss.
\newblock An occupancy discipline and applications.
\newblock {\em SIAM J. Appl. Math.}, 14(6):1266--1274, 1966.

\bibitem{marckert2025}
Jean-François Marckert and Zoé Varin.
\newblock Dispersion models on a circle: universal properties and asymptotic results, 2025.
\newblock arXiv:2507.00737.

\bibitem{Renyi}
Alfr\'ed R\'enyi.
\newblock On a one-dimensional problem concerning random space filling.
\newblock {\em Magyar Tud. Akad. Mat. Kutat\'o{} Int. K\"ozl.}, 3(1-2):109--127, 1958.

\bibitem{SpiroSubset}
Sam Spiro.
\newblock Subset parking functions.
\newblock {\em J. Integer Seq.}, 22(7):Article 19.7.3, 15 pages, 2019.

\bibitem{Stanley1}
Richard~P. Stanley.
\newblock Parking functions and noncrossing partitions.
\newblock {\em Electron. J. Combin.}, 4(2):Paper No. R20, 14 pages, 1997.
\newblock The Wilf Festschrift (Philadelphia, PA, 1996).

\bibitem{Stanley2}
Richard~P. Stanley.
\newblock Hyperplane arrangements, parking functions and tree inversions.
\newblock In {\em Mathematical essays in honor of {G}ian-{C}arlo {R}ota ({C}ambridge, {MA}, 1996)}, volume 161 of {\em Progr. Math.}, pages 359--375. Birkh\"auser Boston, Boston, MA, 1998.

\bibitem{PS2}
Richard~P. Stanley and Jim Pitman.
\newblock A polytope related to empirical distributions, plane trees, parking functions, and the associahedron.
\newblock {\em Discrete Comput. Geom.}, 27(4):603--602, 2002.

\bibitem{stanley2023}
Richard~P. Stanley and Mei Yin.
\newblock Some enumerative properties of parking functions.
\newblock {\em Comb. Theory.}, 5(4):Article \# 13, 39 pages, 2025.

\bibitem{Strehl}
Volker Strehl.
\newblock Identities of {R}othe-{A}bel-{S}chl\"afli-{H}urwitz-type.
\newblock {\em Discrete Math.}, 99(1-3):321--340, 1992.

\bibitem{tian2022}
Melanie Tian and Enrique Trevi\~no.
\newblock Generalizing parking functions with randomness.
\newblock {\em Electron. J. Combin.}, 29(3):Paper No. P3.13, 2022.

\bibitem{yan2015parking}
Catherine~H. Yan.
\newblock Parking functions.
\newblock In {\em Handbook of enumerative combinatorics}, pages 859--918. Chapman and Hall/CRC, 2015.

\end{thebibliography}

\end{document}